\documentclass[11pt]{amsart}
\usepackage[margin=1.1in]{geometry}
\usepackage{amsmath,amssymb,amsthm,mathtools,booktabs}
\usepackage[expansion=false]{microtype}
\usepackage{xcolor}
\usepackage[hidelinks]{hyperref}
\hypersetup{pdftitle={Strong convergence of the degree regular block model by the polynomial method},pdfauthor={Lewis Bowen}}
\numberwithin{equation}{section}

\newtheorem{theorem}{Theorem}[section]
\newtheorem{lemma}[theorem]{Lemma}
\newtheorem{proposition}[theorem]{Proposition}
\newtheorem{corollary}[theorem]{Corollary}
\theoremstyle{definition}
\newtheorem{example}[theorem]{Example}
\theoremstyle{remark}
\newtheorem{remark}[theorem]{Remark}

\newcommand{\C}{\mathbb C}
\newcommand{\R}{\mathbb R}
\newcommand{\Z}{\mathbb Z}

\newcommand{\E}{\mathbb E}
\newcommand{\Prob}{\mathbb P}
\newcommand{\one}{\mathbf 1}
\DeclareMathOperator{\Tr}{Tr}
\DeclareMathOperator{\tr}{tr}
\DeclareMathOperator{\Fix}{Fix}
\DeclareMathOperator{\fix}{fix}
\DeclareMathOperator{\supp}{supp}
\DeclareMathOperator{\spec}{spec}
\DeclareMathOperator{\rad}{rad}

\newcommand{\A}{\mathcal A}          % set of colors
\newcommand{\Lt}{\mathcal S}         % set of the 2d letters
\newcommand{\cyc}{\mathcal Z}        % cyclically reduced words
\newcommand{\NB}{\mathbf B}          % color non-backtracking matrix
\newcommand{\Cau}{\mathcal C}        % Cauchy transform
\newcommand{\norm}[1]{\lVert #1\rVert}
\newcommand{\abs}[1]{\lvert #1\rvert}
\newcommand{\ind}[1]{\mathbf 1[#1]}
\newcommand{\eps}{\varepsilon}

\title{Strong convergence of the degree regular block model\\ by the polynomial method}
\author{Lewis Bowen}
\address{Department of Mathematics, The University of Texas at Austin}
\date{November 2026}

\begin{document}

\begin{abstract}
We study the degree regular block model (DRBM): a random graph on $N$ vertices, built from $d$ random permutations, in which the vertices are colored, with a prescribed number of vertices of each color and a prescribed number of edges between each pair of colors.
Every vertex has degree $2d$.
We prove that the permutation matrices of this model, restricted to the orthogonal complement of the constant vectors, converge strongly to the direct sum of the regular representation of the free group and a Koopman representation that records the color structure.
The strong limit differs from the weak limit, which is the regular representation alone: the Koopman representation contributes eigenvalue outliers.
In other words, for every fixed matrix-valued noncommutative polynomial, the norm of the polynomial evaluated at the random permutations converges in probability to the norm of the polynomial evaluated at the limiting representation, and the probability that the norm exceeds its limit by a fixed amount is $O(1/N)$.
For the adjacency matrix, we express the first-order correction to the spectrum through the eigenvalues of an explicit finite matrix.
We deduce that the second eigenvalue is at most $2\sqrt{2d-1}+\eps$ unless the color structure forces an outlier, and we locate the outlier in that case.
The proof uses the polynomial method of Chen, Garza-Vargas, Tropp, and van Handel.
\end{abstract}

\maketitle
\tableofcontents

%==============================================================
\section{Introduction}\label{sec:intro}
%==============================================================

Choose $d$ permutations $\sigma_1,\dots,\sigma_d$ of a set of $N$ points, and join each point $v$ to its image $\sigma_i(v)$ for every $i\in\{1,\dots,d\}$.
The result is a graph in which every vertex has degree $2d$.
When the permutations are random, short cycles are rare, so near each vertex the graph looks like the infinite regular tree of degree $2d$.
This paper compares the spectrum of such a graph with the spectrum of that tree, in a setting where the vertices are colored and the random permutations are required to respect the colors.
We first explain what is known without colors (Sections~\ref{sec:gap} and~\ref{sec:strong}), then describe the model with colors (Section~\ref{sec:drbm}), and then state our results (Section~\ref{sec:results}).

\subsection{Spectral gaps of regular graphs}\label{sec:gap}

Let $G$ be a graph on $N$ vertices in which every vertex has degree $2d$.
Its adjacency matrix $A$ has entry $A_{uv}$ equal to the number of edges between $u$ and $v$, where a loop counts twice.
The constant vector $\one=(1,\dots,1)$ satisfies $A\one=2d\,\one$, and $2d$ is the largest eigenvalue of $A$.
The other eigenvalues control how fast a random walk on $G$ forgets its starting point; graphs for which they are small are called expanders, and they are useful in computer science, group theory, and number theory \cite{HLW}.
Write $\varrho(G)\coloneqq\norm{A|_{\one^\perp}}$ for the largest absolute value of the other eigenvalues.

The Alon--Boppana bound states that every sequence of graphs $G_N$ with $N\to\infty$ vertices and degree $2d$ satisfies $\varrho(G_N)\ge 2\sqrt{2d-1}-o(1)$ \cite{Nil}.
The number $2\sqrt{2d-1}$ is the norm of the adjacency operator of the infinite $2d$-regular tree \cite{Kes}, and the bound expresses that closed walks in $G_N$ unfold to closed walks in the tree.
Graphs with $\varrho(G)\le 2\sqrt{2d-1}$ are called Ramanujan graphs, and they exist by number-theoretic constructions \cite{LPS,Mar}.
Alon conjectured that random regular graphs are nearly Ramanujan \cite{Alo}.
Friedman proved this: if $G_N$ is built from $d$ independent uniformly random permutations of $N$ points, then for every $\eps>0$,
\begin{equation}\label{eq:friedman}
 \Prob\bigl(\varrho(G_N)\le 2\sqrt{2d-1}+\eps\bigr)\to1\qquad(N\to\infty)
\end{equation}
\cite{Fri}.
Bordenave found a shorter proof \cite{Bor}; Huang and Yau improved the rate of convergence \cite{HY}, and Huang, McKenzie, and Yau obtained the optimal rate \cite{HMY}.

\subsection{Strong convergence and the polynomial method}\label{sec:strong}

The tree is the Cayley graph of the free group $F_d$ on generators $s_1,\dots,s_d$.
The left regular representation $\lambda$ of $F_d$ on $\ell^2(F_d)$ is given by $\lambda(g)\delta_h=\delta_{gh}$ for all $g,h\in F_d$, and the adjacency operator of the tree is $\sum_\ell\lambda(\ell)$, where $\ell$ ranges over the $2d$ letters $s_1^{\pm1},\dots,s_d^{\pm1}$.
Likewise the adjacency matrix of $G_N$ is $\sum_\ell S_{N,\ell}$, where $S_{N,\ell}$ is the permutation matrix of $\sigma_i$ for $\ell=s_i$ and its transpose for $\ell=s_i^{-1}$.
In these terms, \eqref{eq:friedman} says that $\norm{(\sum_\ell S_{N,\ell})|_{\one^\perp}}$ converges in probability to $\norm{\sum_\ell\lambda(\ell)}$.
The restriction to $\one^\perp$ is necessary because the permutation matrices fix $\one$, while $\ell^2(F_d)$ contains no vector fixed by $\lambda$.

One may replace the adjacency matrix by an arbitrary polynomial in the permutation matrices.
Let $P=\sum_{g}P_g\otimes g$ be a finite sum with $g\in F_d$ and coefficients $P_g\in M_D(\C)$ for some fixed $D$.
For any unitary representation $X$ of $F_d$, put $P(X)=\sum_g P_g\otimes X(g)$.
Bordenave and Collins proved that for $d$ independent uniform permutations and for every such $P$, the norm of $P$ evaluated at the restricted permutation matrices converges in probability to $\norm{P(\lambda)}$ \cite{BC}.
This is an instance of \emph{strong convergence}, a notion introduced by Haagerup and Thorbjørnsen for Gaussian random matrices \cite{HT}.
It strengthens the older \emph{weak convergence} due to Voiculescu and Nica \cite{Voi,Nic}, which says that normalized traces of polynomials converge.
Weak convergence is blind to outliers: a single eigenvalue far from the bulk does not change a normalized trace but changes the norm completely.
In the strong convergence theorems we know of, the strong limit coincides with the weak limit; the model studied here is different (Section~\ref{sec:results}).
Strong convergence has led to optimal spectral gaps for random lifts of graphs \cite{BC} and for random hyperbolic surfaces \cite{HM}, and to results on operator algebras \cite{HT}; see the survey \cite{vH}.

The proofs of Friedman and of Bordenave and Collins estimate moments $\E\tr(\,\cdot\,)^p$ for exponents $p$ that grow with $N$, and they require delicate combinatorics.
Chen, Garza-Vargas, Tropp, and van Handel found a different route, the \emph{polynomial method} \cite{CGTV}.
Its starting point is that for every real polynomial $h$ of degree $q$, the expectation of the normalized trace of $h(P(S_N))$ is a rational function of $1/N$ whose numerator and denominator have degree $O(q)$.
This holds because the expectation is a finite combination of expected numbers of fixed points of words in the permutations, and these are expected numbers of embeddings of small graphs.
A classical inequality of A.~Markov bounds the derivative of a polynomial by its size, and it converts this soft algebraic information into a quantitative expansion
\[
 \E\tr h(P(S_N))=\nu_0(h)+\frac{\nu_1(h)}N+O\Bigl(\frac1{N^2}\Bigr)
\]
with explicit control of the error in terms of the smoothness of $h$.
Here $\nu_0$ is the spectral distribution of the limit and $\nu_1$ is a new object, the first-order correction.
If one shows that $\nu_1$ is supported in $[-R,R]$, where $R$ is the norm of the limit (the support of $\nu_0$ lies in the spectrum of the limit, hence in $[-R,R]$), then choosing $h$ to vanish on a neighborhood of $[-R,R]$ and to be at least $1$ outside a slightly larger interval shows that the expected number of eigenvalues beyond $R+\eps$ is $O(1/N)$.
This gives short proofs of Friedman's theorem and of the theorem of Bordenave and Collins, with a tail bound of order $1/N$ \cite[Theorems~3.4 and~3.9]{CGTV}.

\subsection{The degree regular block model}\label{sec:drbm}

Real networks are rarely homogeneous.
The stochastic block model of Holland, Laskey, and Leinhardt \cite{HLL} divides the vertices into communities, called blocks or colors, and lets the probability of an edge depend on the colors of its endpoints.
It is the standard benchmark for community detection, and its spectral properties are well understood \cite{Abb}.
For sparse graphs the relevant spectral information is carried by the non-backtracking matrix, and communities can be detected better than by guessing above the Kesten--Stigum threshold, at which the second eigenvalue of that matrix becomes larger than the square root of the first \cite{DKMZ,BLM}.
This paper concerns a version of the block model in which all degrees are equal, and the number of edges between colors is prescribed exactly rather than on average.

The DRBM was introduced in \cite{BMR}; the model studied here is its permutation version.
The data of the model are as follows.
Fix $d\ge2$, a finite set $\A$ of colors, and a probability vector $\pi$ on $\A$ with all entries positive.
For each $i\in\{1,\dots,d\}$ fix a probability vector $\pi_i$ on $\A\times\A$ whose two marginals both equal $\pi$.
We interpret $\pi(a)$ as the fraction of vertices in color $a$, and $\pi_i(a,b)$ as the fraction of vertices that lie in color $a$ and are sent to color $b$ by $\sigma_i$.
All numbers $\pi(a)$ and $\pi_i(a,b)$ are assumed rational, and a size $N$ is \emph{admissible} if $N\pi_i(a,b)$ is an integer for all $i,a,b$.
For admissible $N$, the \emph{degree regular block model} (DRBM) is the uniform random choice of a map $\chi\colon\{1,\dots,N\}\to\A$ and permutations $\sigma_1,\dots,\sigma_d$ of $\{1,\dots,N\}$ subject to the following constraint: for all $i\in\{1,\dots,d\}$ and all $a,b\in\A$, exactly $N\pi_i(a,b)$ vertices $v$ satisfy $\chi(v)=a$ and $\chi(\sigma_i(v))=b$.
The graph $G_N$ joins each vertex $v$ to $\sigma_i(v)$ for every $i$.
With a single color, the DRBM is the uniform permutation model of Section~\ref{sec:gap}.

Colors change the spectrum, and they do so in a way that survives as $N\to\infty$.
If most edges stay inside colors, then functions that are constant on colors are almost preserved by the adjacency matrix, and this produces eigenvalues far from $[-2\sqrt{2d-1},2\sqrt{2d-1}]$.
In the extreme case of two colors with all edges between the colors, the graph is bipartite, and $-2d$ is an eigenvalue.
Thus the norm of $A|_{\one^\perp}$ cannot converge to the norm of the tree operator $\sum_\ell\lambda(\ell)$ in general, and the limit has to record the colors.

The limit has two parts.
The first part is $\lambda$, as before.
For the second part, label the vertices of the tree by colors as follows.
Choose the color of the root with law $\pi$, and then label outward along edges by a Markov chain, using the transition probability $\pi_i(a,c)/\pi(a)$ along an edge in the direction of $s_i$, and $\pi_i(c,a)/\pi(a)$ in the direction of $s_i^{-1}$.
Since the marginals of $\pi_i$ equal $\pi$, the law $\mu$ of the resulting random labeling is invariant under the action of $F_d$ by translations of the tree.
This action defines the \emph{Koopman representation} $\kappa$ of $F_d$ on $L^2(\mu)$.
Constant functions form an invariant line that corresponds to the constant vector $\one$, and $\kappa^0$ denotes the restriction of $\kappa$ to the orthogonal complement of the constants.
The representation $\kappa^0$ describes how the random graph sees its own color structure, and Section~\ref{sec:lower} makes this precise.
Sections~\ref{sec:model} and~\ref{sec:limit} contain the precise definitions.

\subsection{Results}\label{sec:results}

Let $U_N$ denote the representation of $F_d$ on $\one^\perp\subset\C^N$ by permutation matrices, and let $\lambda\oplus\kappa^0$ be the direct sum of the two limiting representations.
Our main result is strong convergence of $U_N$ to $\lambda\oplus\kappa^0$.

\begin{theorem}[Strong convergence]\label{thm:main}
Let $D\ge1$ and let $P\in M_D(\C)\otimes\C[F_d]$.
Then, as $N\to\infty$ along admissible sizes,
\[
 \norm{P(U_N)}\longrightarrow\norm{P(\lambda\oplus\kappa^0)}\quad\text{in probability.}
\]
Moreover, for every $\eps>0$,
\[
 \Prob\bigl(\norm{P(U_N)}\ge\norm{P(\lambda\oplus\kappa^0)}+\eps\bigr)=O\Bigl(\frac1N\Bigr),
\]
where the implied constant depends on $P$, $\eps$, and the data of the model.
\end{theorem}

\medskip
\noindent\textbf{The strong limit is not the weak limit.}
The model converges weakly to the regular representation $\lambda$ alone: by Theorem~\ref{thm:smooth} and \eqref{eq:perp}, $\frac1{DN}\E\Tr h(P(U_N))\to(\tr_D\otimes\tau)(h(P(\lambda)))$ for every polynomial $h$.
But it converges strongly to $\lambda\oplus\kappa^0$, and the Koopman representation $\kappa^0$ contributes to the norm.
For the adjacency matrix, $\norm{A(\lambda\oplus\kappa^0)}$ can be strictly larger than $\norm{A(\lambda)}=2\sqrt r$, because $A(\kappa^0)$ can have spectrum outside $[-2\sqrt r,2\sqrt r]$ (Example~\ref{ex:two}, Theorem~\ref{thm:outliers}, and Corollary~\ref{cor:specK}).
We are not aware of an earlier strong convergence theorem for a free group on at least two generators in which the strong limit differs from the weak limit.
For a single random matrix the phenomenon is familiar: if $G$ is drawn from the GUE and $v$ is a fixed unit vector, then for $t>1$ the matrix $t\,vv^*+G$ has an eigenvalue outside the bulk with probability $1-o(1)$, although its spectral measure converges to the semicircle law (an instance of the BBP transition \cite{BBP}, which was first established for sample covariance matrices).
In the polynomial method the difference appears as follows: the weak limit is determined by the zeroth-order coefficient $\nu_0$, while the strong limit also depends on the first-order coefficient $\nu_1$, through its support outside the bulk (Proposition~\ref{prop:support}).
\medskip

For a single color, $\kappa^0$ acts on the zero space, and Theorem~\ref{thm:main} is the theorem of Bordenave and Collins \cite{BC} with the tail bound of \cite[Theorem~3.9]{CGTV}.
Theorem~\ref{thm:main} requires no irreducibility or reversibility of the transitions $\pi_i(a,\cdot)/\pi(a)$.
Remark~\ref{rem:free} explains when the summand $\lambda$ can be dropped from the limit.
The proof also gives a polynomial dependence on $\eps$ in the tail bound, and hence a convergence rate for the upper bound: $\norm{P(U_N)}\le\norm{P(\lambda\oplus\kappa^0)}+O_{\mathbb P}(N^{-1/9})$ (Proposition~\ref{prop:rate}).

\subsubsection{Results on the adjacency matrix}\label{sec:results-adjacency}

For the adjacency matrix we obtain explicit information.
Let $A_N^\circ$ be the restriction to $\one^\perp$ of the adjacency matrix of $G_N$, and put $r=2d-1$.
Section~\ref{sec:adjacency} defines a nonnegative matrix $\NB$ with $2d\abs{\A}$ rows and columns, called the \emph{color non-backtracking matrix}: it describes non-backtracking walks on the tree with the Markov color labels.
Every row of $\NB$ sums to $r$, so $r$ is an eigenvalue of $\NB$.
All eigenvalues $\zeta$ of $\NB$ with $\abs{\zeta}>\sqrt r$ turn out to be real.
Let $R_1$ be the maximum of $2\sqrt r$ and of $\abs{\zeta+r/\zeta}$ over all such $\zeta$, after removing one copy of the eigenvalue $r$.

\begin{theorem}[Second eigenvalue]\label{thm:gap}
For every $\eps>0$, $\Prob\bigl(\norm{A_N^\circ}\ge R_1+\eps\bigr)=O(1/N)$.
\end{theorem}

If $\NB$ has no eigenvalue of modulus larger than $\sqrt r$ other than one copy of $r$, then $R_1=2\sqrt r$, and the DRBM is near-Ramanujan.
For a single color this recovers Friedman's theorem.
The following example shows what happens in general.

\begin{example}[Two colors]\label{ex:two}
Let $\A=\{1,2\}$, let $\pi$ be uniform, and let $\theta\in(-1,1)$ be rational.
For every $i$ put $\pi_i(a,a)=(1+\theta)/4$ and $\pi_i(a,b)=(1-\theta)/4$ for $a\ne b$.
Then Theorem~\ref{thm:gap} holds with $R_1=2\sqrt r$ if $\abs\theta\le r^{-1/2}$, and with $R_1=r\abs\theta+1/\abs\theta$ if $\abs\theta>r^{-1/2}$.
\end{example}

The threshold $\abs\theta=r^{-1/2}$ is the Kesten--Stigum threshold for this model.
Below it the color structure is invisible to the norm; above it, an outlier appears at $r\theta+1/\theta$.

We also count the eigenvalues of $A_N$ outside the bulk in the case that is the permutation analogue of the DRBM of~\cite{BMR}.
Suppose $\pi_i=\bar\pi$ for all $i$, where $\bar\pi(a,c)=\bar\pi(c,a)$ for all $a,c\in\A$, and put $T(a,c)\coloneqq\bar\pi(a,c)/\pi(a)$, so that $\Pi_\ell=T$ for every letter $\ell$.
The matrix $T$ is reversible with respect to $\pi$, so its eigenvalues are real; list them, with multiplicity, as $1=t_1,t_2,\dots$ in order of decreasing modulus.
Let $k_*\coloneqq\#\{j:\abs{t_j}>r^{-1/2}\}$, and let $\lambda_j\coloneqq rt_j+1/t_j$ for $j\le k_*$; thus $\lambda_1=2d$.
(With $d_{\rm BMR}=2d$ and $M(a,c)=\bar\pi(a,c)/(\pi(a)\pi(c))$, the matrix $T$ is the matrix $M\operatorname{Diag}(\pi)$ of~\cite{BMR}, and $k_*$ is the number called $\ell$ in~\cite[Conjecture~2.6]{BMR}.)
For $\eta>0$, let $\mathrm{Out}_N(\eta)$ be the number of eigenvalues of $A_N$, counted with multiplicity, of modulus larger than $2\sqrt r+\eta$.
\begin{theorem}[Outliers of the adjacency matrix]\label{thm:outliers}
Let $\eta>0$ be such that $2\sqrt r+\eta\notin\{\abs{\lambda_j}:j\le k_*\}$, and let $k_\eta\coloneqq\#\{j\le k_*:\abs{\lambda_j}>2\sqrt r+\eta\}$.
Then $\E\,\mathrm{Out}_N(\eta)\to k_\eta$ and $\Prob(\mathrm{Out}_N(\eta)=k_\eta)\to1$.
In particular, $\abs{\lambda_j}>2\sqrt r$ for all $j\le k_*$, and with $\eta_0\coloneqq\min_{j\le k_*}\abs{\lambda_j}-2\sqrt r>0$:
\begin{enumerate}
\item[(a)] for every $\eta>0$, with high probability at most $k_*$ eigenvalues of $A_N$ have modulus larger than $2\sqrt r+\eta$;
\item[(b)] for $0<\eta<\eta_0$, with high probability exactly $k_*$ eigenvalues of $A_N$ have modulus larger than $2\sqrt r+\eta$.
\end{enumerate}
\end{theorem}
Statements~(a) and~(b) are the analogue, for the permutation model, of Conjecture~2.6 of~\cite{BMR}.
The theorem is proved in Section~\ref{sec:outliers}.
\begin{corollary}[The spectrum of $A(\kappa^0)$ outside the bulk]\label{cor:specK}
In the setting of Theorem~\ref{thm:outliers}, let $A(\kappa^0)=\sum_\ell\kappa^0(\ell)$.
Then
\[
 \spec A(\kappa^0)\setminus[-2\sqrt r,2\sqrt r]=\{\lambda_j:2\le j\le k_*\}.
\]
Each $\lambda_j$ with $2\le j\le k_*$ is an eigenvalue of $A(\kappa^0)$, and its eigenspace has dimension at least $\#\{j'\ge2:\lambda_{j'}=\lambda_j\}$; the eigenfunctions are the $L^2$ limits of the Kesten--Stigum martingales of Section~\ref{sec:eigenfn}.
\end{corollary}
Together with Theorem~\ref{thm:main}, the corollary says that the outliers of $A_N^\circ$ accumulate exactly at these atoms; Theorem~\ref{thm:outliers} adds their multiplicities.

\begin{remark}[Relation to work in progress with Embry]\label{rem:embry}
In a work in progress with Alexandra Embry~\cite{BE}, we prove strong convergence for a configuration model variant of the DRBM by the high-trace method, including a proof of Conjecture~2.6 of~\cite{BMR} for that model. The errors bounds are not as strong as the ones in this paper.
\end{remark}

\subsection{Ideas of the proof and organization of the paper}\label{sec:ideas}

The proof of Theorem~\ref{thm:main} has three steps.
\begin{enumerate}
\item[(i)] \emph{Rationality.}
Expected numbers of fixed points of words are rational functions of $1/N$ with controlled degrees.
The proof counts embeddings of quotient graphs of the walk of a word, and the color constraints enter through exact formulas for the probability of prescribed edges (Sections~\ref{sec:fixed} and~\ref{sec:rational}).
The polynomial method of \cite{CGTV} then gives the expansion with coefficients $\nu_0,\nu_1,\dots$ (Section~\ref{sec:master}).
\item[(ii)] \emph{Support of the first-order coefficient.}
This is the heart of the paper.
For a linear polynomial $P$, we show that $\nu_1$, after removal of the constants, is supported in the interval $[-R,R]$, where $R=\norm{P(\lambda\oplus\kappa^0)}$.
We compute the Cauchy transform of $\nu_1$ from an identity of Ihara--Bass type, due to Bordenave and Collins, between $\det(z-P(S_N))$ and the determinant of a weighted non-backtracking operator.
The Cauchy transform is a sum of two terms.
The first is the logarithmic derivative of a finite determinant, which records the color structure (Sections~\ref{sec:reduction}--\ref{sec:cycles}).
The second is a convergent series over repeated cycles (Sections~\ref{sec:repeated}--\ref{sec:cauchy}).
\item[(iii)] \emph{From linear to arbitrary polynomials.}
Pisier's linearization trick expresses the norm of any $P$ as a monotone function of the norm of one self-adjoint linear polynomial, so the tail bound for linear polynomials suffices.
A matching lower bound follows from local convergence of the random graph to the labeled tree (Section~\ref{sec:completion}).
\end{enumerate}
For the adjacency matrix, the same plan can be carried out by hand, because the Cauchy transform of $\nu_1$ becomes a rational expression in the eigenvalues of $\NB$.
Section~\ref{sec:adjacency} does this and proves Theorem~\ref{thm:gap} and the claim of Example~\ref{ex:two}.
Section~\ref{sec:adjacency} is independent of Sections~\ref{sec:limit}--\ref{sec:completion}, and it is a good place to see the method at work.
Both parts use only Theorems~\ref{thm:master} and~\ref{thm:smooth}, Proposition~\ref{prop:cycles}, and Lemma~\ref{lem:divisors} from the earlier sections.
Section~\ref{sec:outliers} proves Theorem~\ref{thm:outliers}, which counts the eigenvalues of $A_N$ outside the bulk when the tables $\pi_i$ are symmetric and do not depend on $i$.
Section~\ref{sec:remarks} collects remarks on the literature.

\subsection{\texorpdfstring{Methodology and AI disclosure}{Methodology and AI disclosure}}\label{sec:methodology}

This project began with my PhD student Alexandra Embry.
Her thesis proves an analog of Friedman's Theorem for the DRBM using the high-trace method; modeled after \cite{BLM}.
Shortly before this was finished, the paper \cite{CGTV} was posted.
With that in hand, I wrote sections 1-6.1 of the present paper but was stuck on some combinatorial problems.
In September 2026, it became clear that Chat GPT would be useful and so I asked it to finish this paper.
It proved the analog of Friedman's theorem (Theorem~\ref{thm:gap} of the present paper) but got stuck there.
So I asked it to prove strong convergence of the high-trace method using Allie and mine's proof of Friedman's Theorem.
That succeeded and from the lessons learned, it was able to finish the current paper.

Alas, it was poorly written.
So I had Claude rewrite the paper using books by Halmos et al and Krantz as guides for how to write mathematics.
I have digested the paper, revised it to make it more readable and take full responsibility for its content. 

\subsection{Acknowledgments}\label{sec:acknowledgments}

I would like to thank Alexandra Embry for her persistence in working through the high-trace version of this project.
It would not have been finished otherwise.
Thanks also to Charles Bordenave and Jorge Garza-Vargas for inspiring conversations.
I was supported by NSF grants DMS-2154680 and DMS-2453399.

%==============================================================
\section{The model and notation}\label{sec:model}
%==============================================================

\subsection{\texorpdfstring{Letters, words, and color data}{Letters, words, and color data}}\label{sec:data}

Fix an integer $d\ge2$ and put $r\coloneqq2d-1$.
Let $F_d$ be the free group with free generators $s_1,\dots,s_d$, and let $e$ be its identity.
The elements of $\Lt\coloneqq\{s_1^{\pm1},\dots,s_d^{\pm1}\}$ are called \emph{letters}; there are $2d$ of them.
Every $g\in F_d$ has a unique \emph{reduced word} $g=\ell_1\cdots\ell_k$ with $\ell_j\in\Lt$ and $\ell_{j+1}\ne\ell_j^{-1}$ for $1\le j<k$, and $\abs g\coloneqq k$ is the length of $g$.
A reduced word with $k\ge1$ is \emph{cyclically reduced} if $\ell_1\ne\ell_k^{-1}$.
Let $\cyc_n$ be the set of cyclically reduced words of length $n\ge1$.

The color data are the following.
\begin{itemize}
\item A finite set $\A$, whose elements are called \emph{colors} and are denoted $a,b,c$.
\item A probability vector $\pi$ on $\A$ with $\pi(a)>0$ for all $a\in\A$. Put $\pi_*\coloneqq\min_{a\in\A}\pi(a)$.
\item For each $i\in\{1,\dots,d\}$, a probability vector $\pi_i$ on $\A\times\A$ such that
\begin{equation}\label{eq:marginals}
 \sum_{b\in\A}\pi_i(a,b)=\pi(a)=\sum_{b\in\A}\pi_i(b,a)\qquad\text{for all }a\in\A\text{ and }i\in\{1,\dots,d\}.
\end{equation}
\end{itemize}
Colors of zero mass play no role, so assuming $\pi(a)>0$ loses nothing.
All numbers $\pi_i(a,b)$ are rational.
Fix a positive integer $N_0$ such that $N_0\pi_i(a,b)\in\Z$ for all $i,a,b$; then $N_0\pi(a)\in\Z$ for all $a$ by \eqref{eq:marginals}.
A positive integer $N$ is \emph{admissible} if $N_0$ divides $N$.
All limits $N\to\infty$ below run through admissible $N$.

\subsection{The measure}\label{sec:measure}

Let $[N]=\{1,\dots,N\}$.
For admissible $N$, let $\Omega_N$ be the set of pairs $(\chi,\sigma)$ where $\chi\colon[N]\to\A$ and $\sigma=(\sigma_1,\dots,\sigma_d)$ is a $d$-tuple of permutations of $[N]$, subject to
\begin{equation}\label{eq:table}
 \bigl|\{v\in[N]:\chi(v)=a,\ \chi(\sigma_i(v))=b\}\bigr|=N\pi_i(a,b)\qquad\text{for all }i\in\{1,\dots,d\}\text{ and }a,b\in\A.
\end{equation}
Summing \eqref{eq:table} over $b$ shows $|\chi^{-1}(a)|=N\pi(a)$ for all $a$.
The set $\Omega_N$ is nonempty, by the construction in Lemma~\ref{lem:sampling}.
The \emph{degree regular block model} is the uniform probability measure on $\Omega_N$.
We write $\E$ and $\Prob$ for expectation and probability under this measure, and we call $\chi(v)$ the color of $v$.

\begin{lemma}[Sampling]\label{lem:sampling}
Let $(\chi,\sigma)$ be generated in three stages.
\begin{enumerate}
\item[(1)] Choose $\chi$ uniformly among maps $[N]\to\A$ with $|\chi^{-1}(a)|=N\pi(a)$ for all $a$.
\item[(2)] For each $i$, independently, choose $\tilde\chi_i\colon[N]\to\A$ uniformly among maps with $|\{v:\chi(v)=a,\ \tilde\chi_i(v)=b\}|=N\pi_i(a,b)$ for all $a,b$.
\item[(3)] For each $i$, independently, choose a permutation $\sigma_i$ uniformly among those with $\sigma_i(\tilde\chi_i^{-1}(b))=\chi^{-1}(b)$ for all $b$.
\end{enumerate}
Then $(\chi,\sigma)$ is uniformly distributed on $\Omega_N$.
\end{lemma}

\begin{proof}
Each outcome of the construction lies in $\Omega_N$, because $\chi\circ\sigma_i=\tilde\chi_i$.
Conversely, each $(\chi,\sigma)\in\Omega_N$ arises from exactly one sequence of choices, namely $\tilde\chi_i=\chi\circ\sigma_i$.
The number of choices in stage~(2) is the same for every $\chi$, namely $\prod_a\bigl[(N\pi(a))!/\prod_b(N\pi_i(a,b))!\bigr]$, and the number of choices in stage~(3) is $\prod_b(N\pi(b))!$ for every $\tilde\chi_i$.
So every element of $\Omega_N$ has the same probability.
\end{proof}

The graph $G_N$ of the model has vertex set $[N]$ and joins $v$ to $\sigma_i(v)$ for all $v$ and $i$.
It has degree $2d$ and may have loops and multiple edges.

\subsection{Operators}\label{sec:operators}

Extend $\sigma$ to a homomorphism $\sigma\colon F_d\to\operatorname{Sym}([N])$ with $\sigma(s_i)=\sigma_i$, where the product in $\operatorname{Sym}([N])$ is composition of maps.
For $g\in F_d$ let $S_N(g)$ be the permutation matrix on $\C^N$ with $S_N(g)\delta_v=\delta_{\sigma(g)v}$ for all $v\in[N]$.
Then $S_N$ is a unitary representation of $F_d$, and for $\ell\in\Lt$ we write $S_{N,\ell}\coloneqq S_N(\ell)$, so that $S_{N,\ell^{-1}}=S_{N,\ell}^*$.
For $g\in F_d$, put
\[
 \Fix(g,\sigma)\coloneqq\{v\in[N]:\sigma(g)v=v\},\qquad\text{so that}\qquad \Tr S_N(g)=|\Fix(g,\sigma)|.
\]
The constant vector $\one$ is fixed by every $S_N(g)$.
Let $U_N$ be the restriction of $S_N$ to $\one^\perp$; this is again a unitary representation of $F_d$.
The adjacency matrix of $G_N$ is $A_N=\sum_{\ell\in\Lt}S_{N,\ell}$, and $A_N^\circ$ denotes its restriction to $\one^\perp$.
We write $\Tr$ for the unnormalized trace and $\tr_n=n^{-1}\Tr$ for the normalized trace on $n\times n$ matrices.
Since $\one$ is fixed, $\Tr U_N(g)=\Tr S_N(g)-1$.

\subsection{Matrix-valued polynomials}\label{sec:polys}

Let $D\ge1$.
A \emph{matrix-valued polynomial} is an element $P=\sum_{g}P_g\otimes g$ of $M_D(\C)\otimes\C[F_d]$, where the sum is finite and $P_g\in M_D(\C)$ for all $g\in F_d$.
Its \emph{degree} is $\max\{\abs g:P_g\ne0\}$, denoted $q_0$ when $P$ is fixed.
Its adjoint is $P^*=\sum_gP_g^*\otimes g^{-1}$, and $P$ is \emph{self-adjoint} if $P^*=P$.
For a unitary representation $X$ of $F_d$ on a Hilbert space, put $P(X)\coloneqq\sum_gP_g\otimes X(g)$; then $P^*(X)=P(X)^*$.
Put $\norm P_{\max}\coloneqq\sup_X\norm{P(X)}$, where the supremum is over all unitary representations $X$ of $F_d$.
We say that $P$ is \emph{linear} if $P=P_0\otimes e+\sum_{\ell\in\Lt}P_\ell\otimes\ell$; then it is self-adjoint if and only if $P_0=P_0^*$ and $P_{\ell^{-1}}=P_\ell^*$ for all $\ell\in\Lt$.
For $x\in\R$ and a real polynomial or smooth function $h$, we put $\norm h_K\coloneqq\max_{\abs x\le K}\abs{h(x)}$.

The \emph{regular representation} $\lambda$ of $F_d$ on $\ell^2(F_d)$ is given by $\lambda(g)\delta_h=\delta_{gh}$ for all $g,h\in F_d$, and $\tau(T)\coloneqq\langle\delta_e,T\delta_e\rangle$ is its vector state.
Then $\tau(\lambda(g))=1$ if $g=e$ and $\tau(\lambda(g))=0$ otherwise.

\subsection{Transition matrices}\label{sec:transition}

For $a,c\in\A$ and $i\in\{1,\dots,d\}$ put
\begin{equation}\label{eq:Pi}
 \Pi_{s_i}(a,c)\coloneqq\frac{\pi_i(a,c)}{\pi(a)},\qquad \Pi_{s_i^{-1}}(a,c)\coloneqq\frac{\pi_i(c,a)}{\pi(a)}.
\end{equation}
By \eqref{eq:marginals}, each $\Pi_\ell$ is a stochastic matrix, and $\pi$ is a stationary vector for each $\Pi_\ell$.
Moreover $\pi(a)\Pi_\ell(a,c)=\pi(c)\Pi_{\ell^{-1}}(c,a)$ for all $\ell\in\Lt$ and $a,c\in\A$.
Hence $\Pi_{\ell^{-1}}$ is the adjoint of $\Pi_\ell$ for the inner product of $\ell^2(\pi)$, the space $\C^\A$ with $\langle f,g\rangle=\sum_a\pi(a)f(a)\overline{g(a)}$.
We write this as $\Pi_{\ell^{-1}}=\Pi_\ell^*$.
Each $\Pi_\ell$ is a contraction on $\ell^2(\pi)$.
For a cyclically reduced word $z=\ell_1\cdots\ell_n$ put
\begin{equation}\label{eq:cz}
 c(z)\coloneqq\Tr\bigl(\Pi_{\ell_n}\Pi_{\ell_{n-1}}\cdots\Pi_{\ell_1}\bigr)=\Tr\bigl(\Pi_{\ell_1}^*\Pi_{\ell_2}^*\cdots\Pi_{\ell_n}^*\bigr).
\end{equation}
The second equality holds because $\Pi_\ell^*=D_\pi^{-1}\Pi_\ell^{\mathsf T}D_\pi$ with $D_\pi=\operatorname{diag}(\pi)$, so that $\Tr(M^*)=\Tr(M)$ for every product $M$ of the matrices $\Pi_\ell$.
Since a product of stochastic matrices is stochastic, $0\le c(z)\le|\A|$.

\subsection{Conventions}

The letter $C$ denotes a positive constant that depends only on $d$, $\A$, $\pi$, $(\pi_i)$, and $N_0$; its value may change from line to line.
Dependence on other quantities is indicated by subscripts.
The symbol $\coloneqq$ marks a definition.
The letter $\pi$ denotes the probability vector on the colors, except in the proof of Theorem~\ref{thm:smooth} and in Lemma~\ref{lem:inversion}, where it is the number $3.14\ldots$.
Table~\ref{tab:notation} lists the main symbols.

\begin{table}[ht]
\centering
\small
\begin{tabular}{@{}p{0.27\textwidth}p{0.52\textwidth}l@{}}
\toprule
Symbol & Meaning & Defined in\\
\midrule
$d$, $r=2d-1$, $\Lt$, $F_d$ & number of permutations, branching number, letters, free group & \S\ref{sec:data}\\
$\cyc_n$ & cyclically reduced words of length $n$ & \S\ref{sec:data}\\
$\A$, $\pi$, $\pi_i$, $\pi_*$, $N_0$ & colors and color data, admissible sizes & \S\ref{sec:data}\\
$\chi$, $\sigma=(\sigma_i)$ & color map and permutations & \S\ref{sec:measure}\\
$S_N$, $U_N$, $A_N$, $A_N^\circ$ & permutation matrices, restriction to $\one^\perp$, adjacency & \S\ref{sec:operators}\\
$P$, $D$, $q_0$, $\norm P_{\max}$ & polynomial, matrix size, degree, universal norm & \S\ref{sec:polys}\\
$\lambda$, $\tau$ & regular representation, vector state & \S\ref{sec:polys}\\
$\Pi_\ell$, $c(z)$ & transition matrices, cycle weights & \S\ref{sec:transition}\\
$\fix(w)$ & limit of $\E|\Fix(w,\sigma)|$ & Thm.~\ref{thm:firstorder}\\
$\nu_0,\nu_1,\dots$ & expansion coefficients of $\E\tr h(P(S_N))$ & Thm.~\ref{thm:master}\\
$\NB$ & color non-backtracking matrix & \S\ref{sec:cyclic}\\
$\mu$, $\xi$, $\kappa$, $\kappa^0$ & law of color labels on the tree, a labeling, Koopman representation & \S\ref{sec:limit}\\
$W_\ell(z)$, $B_z(X)$, $L_z$ & resolvent weights, weighted non-backtracking operator, population operator & \S\ref{sec:cavity}\\
\bottomrule
\end{tabular}
\caption{Notation.}\label{tab:notation}
\end{table}

%==============================================================
\section{Fixed points of words as sums over quotient graphs}\label{sec:fixed}
%==============================================================

The goal of Sections~\ref{sec:fixed} and~\ref{sec:rational} is to show that the expected number of fixed points of a word is a rational function of $1/N$, and to identify its value at $0$.
This section computes expectations of counts of small subgraphs, and Section~\ref{sec:rational} extracts the rationality.

\subsection{Walks and quotients}\label{sec:quotients}

Let $w=\ell_1\cdots\ell_q\ne e$ be a reduced word.
Because $\sigma(w)$ applies $\sigma(\ell_q)$ first, we read the letters of $w$ from right to left: put $m_j\coloneqq\ell_{q+1-j}$ for $1\le j\le q$.
Let $\sigma$ be given and let $v\in[N]$.
The \emph{walk of $w$ from $v$} is the sequence $x_0=v$, $x_j=\sigma(m_j)x_{j-1}$ for $1\le j\le q$, so that $x_q=\sigma(w)v$.
Let $\mathcal G_\sigma$ be the directed graph with vertex set $[N]$ and, for every $v$ and $i$, an edge labeled $i$ from $v$ to $\sigma_i(v)$.
A step with $m_j=s_i$ follows an $i$-edge forward, and a step with $m_j=s_i^{-1}$ follows an $i$-edge backward.
Every vertex of $\mathcal G_\sigma$ has exactly one outgoing and one incoming edge with each label.

We encode the pattern of coincidences among $x_0,\dots,x_{q-1}$ as follows.
Let $\mathbb Z_q=\mathbb Z/q\mathbb Z$ be the set of positions.
For an equivalence relation $\approx$ on $\mathbb Z_q$, let $\Gamma(w,\approx)$ be the directed labeled graph whose vertices are the classes $[j]$ of positions and which has, for each $j\in\{1,\dots,q\}$, an edge labeled $i$ from $[j-1]$ to $[j]$ if $m_j=s_i$, and from $[j]$ to $[j-1]$ if $m_j=s_i^{-1}$; edges with the same label, source, and target are identified.
The relation $\approx$ is \emph{admissible} if, for every $i$, each vertex of $\Gamma(w,\approx)$ is the source of at most one $i$-edge and the target of at most one $i$-edge.
Let $\mathcal Q(w)$ be the (finite) set of admissible equivalence relations.
A \emph{legal labeling} of $\Gamma=\Gamma(w,\approx)$ is a map $\chi_\Gamma\colon V(\Gamma)\to\A$ such that $\pi_i(\chi_\Gamma(x),\chi_\Gamma(y))>0$ for every $i$-edge from $x$ to $y$.
An \emph{embedding} of $(\Gamma,\chi_\Gamma)$ into $(\chi,\sigma)$ is an injective map $\varphi\colon V(\Gamma)\to[N]$ with $\chi(\varphi(x))=\chi_\Gamma(x)$ for all $x\in V(\Gamma)$ and $\sigma_i(\varphi(x))=\varphi(y)$ for every $i$-edge from $x$ to $y$.
Different relations $\approx$ are different quotients, even when the graphs $\Gamma(w,\approx)$ are isomorphic.

\begin{lemma}[Fixed-point decomposition]\label{lem:decomp}
For every $w\ne e$ and every $(\chi,\sigma)\in\Omega_N$,
\[
 |\Fix(w,\sigma)|=\sum_{\approx\,\in\mathcal Q(w)}\ \sum_{\chi_\Gamma}\ \#\{\text{embeddings of }(\Gamma(w,\approx),\chi_\Gamma)\text{ into }(\chi,\sigma)\},
\]
where $\chi_\Gamma$ runs over the legal labelings of $\Gamma(w,\approx)$.
\end{lemma}

\begin{proof}
Let $v\in\Fix(w,\sigma)$ and let $x_0,\dots,x_q$ be its walk, so that $x_q=x_0$.
Define $j\approx j'$ if $x_j=x_{j'}$ for $j,j'\in\Z_q$.
The map $\iota\colon[j]\mapsto x_j$ is injective, and it maps each edge of $\Gamma(w,\approx)$ to the edge of $\mathcal G_\sigma$ followed by the corresponding step.
Because every vertex of $\mathcal G_\sigma$ has one outgoing and one incoming $i$-edge for each $i$, and $\iota$ is injective, the relation $\approx$ is admissible.
Put $\chi_\Gamma([j])=\chi(x_j)$.
This labeling is legal because \eqref{eq:table} gives $\pi_i(a,b)>0$ whenever $\sigma_i$ sends some vertex of color $a$ to color $b$.
So $v$ determines a triple $(\approx,\chi_\Gamma,\iota)$.

Conversely, let $(\approx,\chi_\Gamma,\varphi)$ be given with $\approx\in\mathcal Q(w)$ and $\varphi$ an embedding.
Put $x_j=\varphi([j])$.
By the definition of the edges of $\Gamma(w,\approx)$ and of embeddings, $x_j=\sigma(m_j)x_{j-1}$ for $1\le j\le q$.
Also $x_q=\varphi([q])=\varphi([0])=x_0$, so $v=x_0$ is in $\Fix(w,\sigma)$.
The two constructions are inverse to each other: the relation recovered from $\varphi$ is $\approx$ because $\varphi$ is injective, and $\iota=\varphi$.
\end{proof}

\subsection{Prescribed arrows and the expected number of embeddings}\label{sec:embeddings}

An \emph{arrow} is a triple $(i,x,y)$ with $i\in\{1,\dots,d\}$ and $x,y\in[N]$, and it is \emph{present} if $\sigma_i(x)=y$.
A finite set $\mathfrak E$ of arrows is \emph{compatible} if, for every $i$, the sources of the arrows labeled $i$ are distinct, and so are their targets.
Given $\chi$ and a compatible set $\mathfrak E$, let $e_{i,a,b}$ be the number of arrows $(i,x,y)\in\mathfrak E$ with $\chi(x)=a$ and $\chi(y)=b$, and put
\[
 \mathrm{out}_{i,a}\coloneqq\sum_be_{i,a,b},\qquad \mathrm{in}_{i,a}\coloneqq\sum_be_{i,b,a}.
\]
Write $(x)_k=x(x-1)\cdots(x-k+1)$ for the falling factorial.

\begin{lemma}[Prescribed arrows]\label{lem:arrows}
Let $\chi$ be a color map with $|\chi^{-1}(a)|=N\pi(a)$ for all $a$, and let $\mathfrak E$ be a compatible set of arrows with $|\mathfrak E|\le N\pi_*$.
Then, conditionally on $\chi$,
\[
 \Prob(\text{all arrows of }\mathfrak E\text{ are present}\mid\chi)=\prod_{i=1}^d\frac{\prod_{a,b\in\A}\bigl(N\pi_i(a,b)\bigr)_{e_{i,a,b}}}{\prod_{a\in\A}\bigl(N\pi(a)\bigr)_{\mathrm{out}_{i,a}}\bigl(N\pi(a)\bigr)_{\mathrm{in}_{i,a}}}.
\]
The right side vanishes if some $e_{i,a,b}$ exceeds $N\pi_i(a,b)$.
\end{lemma}

\begin{proof}
Use Lemma~\ref{lem:sampling}.
Given $\chi$, the permutations $\sigma_1,\dots,\sigma_d$ are independent, so it suffices to treat one $i$.
The arrows labeled $i$ are present exactly when $\sigma_i(x)=y$ for each of them, and this forces $\tilde\chi_i(x)=\chi(y)$ for each of them.
We compute the probability of the forced event first, and then of the permutation event given it.
For the first event, fix a color $a$ and consider the $\mathrm{out}_{i,a}$ sources of color $a$.
Since $\tilde\chi_i$ takes each value $b$ on exactly $N\pi_i(a,b)$ of the $N\pi(a)$ vertices of color $a$, the probability that $\tilde\chi_i$ takes prescribed values on these sources, with value $b$ prescribed $e_{i,a,b}$ times, is $\prod_b(N\pi_i(a,b))_{e_{i,a,b}}/(N\pi(a))_{\mathrm{out}_{i,a}}$.
Given $\tilde\chi_i$, the permutation $\sigma_i$ restricted to $\tilde\chi_i^{-1}(b)$ is a uniform bijection onto $\chi^{-1}(b)$, a set of size $N\pi(b)$.
The $\mathrm{in}_{i,b}$ arrows with targets in color $b$ prescribe the images of $\mathrm{in}_{i,b}$ distinct points of $\tilde\chi_i^{-1}(b)$ at $\mathrm{in}_{i,b}$ distinct points, which has probability $1/(N\pi(b))_{\mathrm{in}_{i,b}}$.
Multiplying gives the formula.
All denominators are nonzero because $\mathrm{out}_{i,a},\mathrm{in}_{i,a}\le|\mathfrak E|\le N\pi_*$.
\end{proof}

For a quotient $\Gamma=\Gamma(w,\approx)$ with a legal labeling $\chi_\Gamma$, let $v_a$ be the number of vertices of color $a$, let $e_{i,a,b}$ be the number of $i$-edges from color $a$ to color $b$, and define $\mathrm{out}_{i,a}$ and $\mathrm{in}_{i,a}$ as above.
Since $\approx$ is admissible, the edge set of $\Gamma$ is a compatible set.
Let $\abs V$ and $\abs E$ denote the numbers of vertices and edges of $\Gamma$.

\begin{lemma}[Expected number of embeddings]\label{lem:embedding}
Let $w\ne e$ have length $q$, and let $N\pi_*\ge q$.
For every $\approx\,\in\mathcal Q(w)$ and every legal labeling $\chi_\Gamma$, the expected number of embeddings of $(\Gamma,\chi_\Gamma)$ is
\begin{equation}\label{eq:embedding}
 \mathsf{Emb}_\Gamma(N)=\frac{\prod_{a}(N\pi(a))_{v_a}\ \prod_{i,a,b}(N\pi_i(a,b))_{e_{i,a,b}}}{\prod_{i,a}(N\pi(a))_{\mathrm{out}_{i,a}}\,(N\pi(a))_{\mathrm{in}_{i,a}}}.
\end{equation}
\end{lemma}

\begin{proof}
For every color map $\chi$ of the model, the number of injective maps $\varphi\colon V(\Gamma)\to[N]$ with $\chi(\varphi(x))=\chi_\Gamma(x)$ is $\prod_a(N\pi(a))_{v_a}$.
For each such map, the probability that $\sigma_i(\varphi(x))=\varphi(y)$ for all edges of $\Gamma$ is given by Lemma~\ref{lem:arrows}, applied to the arrows $(i,\varphi(x),\varphi(y))$; the numbers $e_{i,a,b}$, $\mathrm{out}_{i,a}$, $\mathrm{in}_{i,a}$ of this set of arrows are those of $\Gamma$.
Here $|\mathfrak E|=\abs E\le q\le N\pi_*$.
Multiplying and averaging over $\chi$ gives \eqref{eq:embedding}.
\end{proof}

\subsection{Exploring a neighborhood}\label{sec:explore}

For a vertex $v\in[N]$ and $g\in F_d$, let $\xi_v(g)\coloneqq\chi(\sigma(g)v)$.
Thus $\xi_v$ labels the Cayley tree of $F_d$ by colors, by pulling back the labels of $\mathcal G_\sigma$ along $g\mapsto\sigma(g)v$.
For $n\ge1$ call $v$ \emph{$n$-good} if the map $g\mapsto\sigma(g)v$ is injective on $\{g:\abs g\le n\}$; this means that the ball of radius $n$ around $v$ in $G_N$ is a tree with $2d$ distinct neighbors at each interior vertex.
Let $\mu$ be the law on $\A^{F_d}$ described in Section~\ref{sec:drbm} and defined in Section~\ref{sec:limit}: the root label has law $\pi$, and the labels are generated outward along edges by the transition matrices $\Pi_\ell$.

\begin{lemma}[Local structure]\label{lem:local}
Fix $n\ge1$ and a function $f$ of the labels $(\xi(g))_{\abs g\le n}$ with $\abs f\le1$.
There is a constant $C_n$, depending also on the model, such that for all admissible $N$ the following hold.
\begin{enumerate}
\item[(a)] For every vertex $v$, $\Prob(v\text{ is not }n\text{-good})\le C_n/N$ and $\bigl|\E\,[f(\xi_v)\ind{v\text{ is }n\text{-good}}]-\E_\mu f\bigr|\le C_n/N$.
\item[(b)] For all distinct vertices $v,v'$ and all such functions $f,f'$, $\bigl|\E[f(\xi_v)f'(\xi_{v'})]-\E_\mu f\,\E_\mu f'\bigr|\le C_n/N$.
\end{enumerate}
\end{lemma}

\begin{proof}
Reveal the neighborhoods by exposing one arrow at a time: in each step we choose a vertex $x$ already reached and a letter $\ell$ for which the arrow at $x$ has not been exposed, and we expose $\sigma_i(x)$ if $\ell=s_i$ or $\sigma_i^{-1}(x)$ if $\ell=s_i^{-1}$.
Fix $\chi$ and suppose that $s=O_n(1)$ arrows have been exposed.
Take $\ell=s_i$ and $x$ in color $a$; the case $\ell=s_i^{-1}$ is symmetric.
By Lemma~\ref{lem:arrows}, the conditional probability that $\sigma_i(x)=y$ for a vertex $y$ of color $c$ that has not been the target of an exposed $i$-arrow is
\[
 \frac{N\pi_i(a,c)-e_{i,a,c}}{(N\pi(a)-\mathrm{out}_{i,a})(N\pi(c)-\mathrm{in}_{i,c})}=\frac{\pi_i(a,c)}{N\pi(a)\pi(c)}\Bigl(1+O\bigl(\tfrac sN\bigr)\Bigr),
\]
where $e_{i,a,c}$, $\mathrm{out}_{i,a}$, and $\mathrm{in}_{i,c}$ count the arrows exposed so far.
Summing over the $N\pi(c)-\mathrm{in}_{i,c}$ possible $y$ shows that the color of $\sigma_i(x)$ is $c$ with probability $\Pi_{s_i}(a,c)+O(s/N)$, and, given the color, the new vertex is uniform among the unexposed vertices of that color.
Hence the new vertex coincides with a vertex reached earlier with probability $O(s/N)$.
Since $O_n(1)$ arrows are exposed in total, this proves the first claim of~(a).
On the event that all revealed vertices are distinct, the revealed labels have the law of the Markov labeling up to a factor $1+O_n(1/N)$, which proves the second claim of~(a).
For~(b), expose the neighborhood of $v$ and then that of $v'$.
The two neighborhoods intersect with probability $O_n(1/N)$ by the same computation, and the conditional law of the second one, given the first, is that of the Markov labeling up to $O_n(1/N)$.
\end{proof}

%==============================================================
\section{Rationality and first-order limits}\label{sec:rational}
%==============================================================

\subsection{Rationality}\label{sec:rationality}

For $q\ge1$ and $0\le j<q$ put
\[
 d_j\coloneqq\min\Bigl(d,\Bigl\lfloor\frac q{j+1}\Bigr\rfloor\Bigr),\qquad D_q\coloneqq2\abs\A\sum_{j=0}^{q-1}d_j.
\]
The numbers $d_j$ depend on $q$; the value of $q$ is always clear from context.

\begin{lemma}[Degree estimate]\label{lem:degree}
For every $q\ge1$, $\sum_{j=0}^{q-1}d_j\le q(1+\log d)$, so $D_q\le2\abs\A q(1+\log d)$.
\end{lemma}

\begin{proof}
Let $f(t)=\min(d,q/t)$ for $t>0$.
Since $f$ is decreasing, $\sum_{j=0}^{q-1}d_j\le\sum_{k=1}^qf(k)\le f(1)+\int_1^qf(t)\,dt$.
If $d\le q$, split the integral at $t=q/d$: it equals $d(q/d-1)+q\log d=q-d+q\log d$, and $f(1)=d$, so the total is $q(1+\log d)$.
If $d>q$, then $f(t)=q/t$ on $[1,q]$, and the total is $q+q\log q\le q(1+\log d)$.
\end{proof}

\begin{theorem}[Rationality of expected fixed points]\label{thm:rational}
Let $w\in F_d$ have length $q\ge1$.
There is a polynomial $f_w$ of degree at most $D_q$ such that for every admissible $N$ with $N\ge q/\pi_*$,
\begin{equation}\label{eq:rational}
 \E\,|\Fix(w,\sigma)|=\frac{f_w(1/N)}{g_q(1/N)},\qquad\text{where}\quad g_q(x)\coloneqq\prod_{a\in\A}\ \prod_{j=1}^{q-1}\Bigl(1-\frac{jx}{\pi(a)}\Bigr)^{2d_j}.
\end{equation}
The polynomial $g_q$ depends only on $q$, $d$, and $\pi$, satisfies $g_q(0)=1$, and has degree at most $D_q$.
\end{theorem}

\begin{proof}
By Lemmas~\ref{lem:decomp} and~\ref{lem:embedding}, $\E|\Fix(w,\sigma)|$ is the sum of $\mathsf{Emb}_\Gamma(N)$ over finitely many pairs $(\approx,\chi_\Gamma)$, and $\abs E\le q$ for each.
Fix such a pair and write $x=1/N$.
Define polynomials in $N$ by
\[
 \alpha(N)=\prod_a(N\pi(a))_{v_a},\quad \gamma(N)=\prod_{i,a,b}(N\pi_i(a,b))_{e_{i,a,b}},\quad \beta(N)=\prod_{i,a}(N\pi(a))_{\mathrm{out}_{i,a}}(N\pi(a))_{\mathrm{in}_{i,a}},
\]
so that $\mathsf{Emb}_\Gamma=\alpha\gamma/\beta$, and the degrees of $\alpha$, $\gamma$, $\beta$ are $\abs V$, $\abs E$, $2\abs E$.
We write $\beta$ as a product of factors $N\pi(a)-j$.
For fixed $a$ and $0\le j<q$, the multiplicity of the factor $N\pi(a)-j$ in $\beta$ is $h_{a,j}\coloneqq\#\{i:\mathrm{out}_{i,a}>j\}+\#\{i:\mathrm{in}_{i,a}>j\}$.
Each $i$ with $\mathrm{out}_{i,a}>j$ accounts for at least $j+1$ edges of $\Gamma$ with label $i$, and these edges are distinct for distinct $i$.
Since $\abs E\le q$, there are at most $\min(d,\lfloor q/(j+1)\rfloor)=d_j$ such $i$, and likewise for $\mathrm{in}$, so $h_{a,j}\le2d_j$.
Therefore $\beta$ divides
\[
 B_q(N)\coloneqq\prod_{a\in\A}\ \prod_{j=0}^{q-1}\bigl(N\pi(a)-j\bigr)^{2d_j},
\]
a polynomial of degree $D_q$, and $\delta\coloneqq B_q/\beta$ is a polynomial of degree $D_q-2\abs E$.
Now $\Gamma$ is connected and $\abs E\ge\abs V$ by Lemma~\ref{lem:unicyclic} below.
For a polynomial $p$ of degree $k$ put $p^*(x)=x^kp(1/x)$.
Then
\[
 \mathsf{Emb}_\Gamma(N)=\frac{\alpha\gamma\delta}{B_q}=x^{\abs E-\abs V}\,\frac{\alpha^*(x)\gamma^*(x)\delta^*(x)}{B_q^*(x)}.
\]
The numerator is a polynomial of degree at most $(\abs E-\abs V)+\abs V+\abs E+(D_q-2\abs E)=D_q$.
Moreover $B_q^*(x)=\prod_a\prod_{j=0}^{q-1}(\pi(a)-jx)^{2d_j}=\kappa_q\,g_q(x)$ with the constant $\kappa_q=\prod_a\pi(a)^{2\sum_jd_j}$, because the factors with $j=0$ are constants.
Summing over $(\approx,\chi_\Gamma)$ gives \eqref{eq:rational} with $f_w$ equal to the sum of numerators divided by $\kappa_q$.
The statement on $g_q$ is immediate from its definition, since $\sum_{j=1}^{q-1}2\abs\A d_j\le D_q$.
\end{proof}

\begin{lemma}[Quotients contain a cycle]\label{lem:unicyclic}
Let $w\ne e$ be reduced and $\approx\,\in\mathcal Q(w)$.
Then $\Gamma=\Gamma(w,\approx)$ is connected, and $\abs E\ge\abs V$.
If $\abs E=\abs V$, then $\Gamma$ has exactly one cycle.
\end{lemma}

\begin{proof}
The walk visits every vertex and every edge, so $\Gamma$ is connected.
Consecutive steps $m_j,m_{j+1}$ traverse the same edge in opposite directions only if $m_{j+1}=m_j^{-1}$, because each vertex has at most one outgoing and one incoming edge with each label.
This does not happen, since $w$ is reduced.
Suppose that $\Gamma$ is a tree, which means that it has no loops, no parallel edges, and no cycles.
Choose a step $j\in\{1,\dots,q-1\}$ for which the vertex $[j]$ is as far as possible from $[0]$.
This vertex is different from $[0]$, since otherwise $\Gamma$ would consist of a single vertex with loops, and a loop is a cycle.
The next step leaves $[j]$ along an edge that does not lead farther from $[0]$, and in a tree this edge is the one just used, in reverse.
This contradicts the previous paragraph, so $\Gamma$ is not a tree, and $\abs E\ge\abs V$.
A connected graph with $\abs E=\abs V$ has exactly one cycle.
\end{proof}

\subsection{First-order limits}\label{sec:firstorder}

The following facts about free groups are standard.
Every $g\in F_d\setminus\{e\}$ is uniquely a power $g=u^k$ with $k\ge1$ and $u$ not a proper power, and $u$ is cyclically reduced if $g$ is.
If $z$ and $u$ are cyclically reduced words with $z^{k'}=u^k$ and $u$ not a proper power, then $z=u^j$ for some $j\ge1$ with $jk'=k$.

\begin{theorem}[First-order limit]\label{thm:firstorder}
For every $w\in F_d\setminus\{e\}$, the limit $\fix(w)\coloneqq\lim_{N\to\infty}\E|\Fix(w,\sigma)|$ exists, and $\fix(gwg^{-1})=\fix(w)$ for every $g\in F_d$.
\end{theorem}

\begin{proof}
By Theorem~\ref{thm:rational}, $\E|\Fix(w,\sigma)|=f_w(1/N)/g_q(1/N)$ for large admissible $N$, and $g_q(0)=1$; so the limit exists and equals $f_w(0)$.
Conjugation invariance holds for every $N$, since $|\Fix(gwg^{-1},\sigma)|=|\Fix(w,\sigma)|$.
\end{proof}

The next proposition computes $\fix(w)$ for cyclically reduced $w$.
It is all we need, because Theorem~\ref{thm:firstorder} reduces every word to a cyclically reduced one.

\begin{proposition}[Cycle formula]\label{prop:cycles}
Let $w\in\cyc_t$, and write $w=u^k$ with $u$ not a proper power.
Then $\displaystyle\fix(w)=\sum_{j\mid k}c(u^j)$, the sum running over the positive divisors $j$ of $k$.
\end{proposition}

\begin{proof}
Write $w=\ell_1\cdots\ell_t$ and consider a pair $(\approx,\chi_\Gamma)$ as in Lemma~\ref{lem:decomp}.
We have $\mathsf{Emb}_\Gamma(N)=N^{\abs V-\abs E}\bigl(\kappa_\Gamma+O(1/N)\bigr)$, where
\[
 \kappa_\Gamma=\frac{\prod_a\pi(a)^{v_a}\prod_{i,a,b}\pi_i(a,b)^{e_{i,a,b}}}{\prod_{i,a}\pi(a)^{\mathrm{out}_{i,a}+\mathrm{in}_{i,a}}},
\]
as one sees from \eqref{eq:embedding} by comparing leading coefficients.
By Lemma~\ref{lem:unicyclic}, $\abs E\ge\abs V$, and the pairs with $\abs E>\abs V$ contribute $O(1/N)$.
So $\fix(w)$ is the sum of $\kappa_\Gamma$ over the pairs with $\abs E=\abs V$.

\emph{Structure of the quotients with $\abs E=\abs V$.}
Such a $\Gamma$ is connected with exactly one cycle.
The walk $[0],[1],\dots,[t]=[0]$ is closed, and since $w$ is cyclically reduced, it also has no reversal at the wrap-around from step $t$ to step $1$.
A closed walk without reversals cannot enter a tree attached to the cycle, because it would have to turn around at a leaf.
Since the walk traverses every edge, $\Gamma$ is a cycle, the walk goes around it in one direction, and positions $j,j'$ are in the same class if and only if $j\equiv j'$ modulo the number $n$ of vertices.
Then $m_{j+n}=m_j$ for all $j$, so $n$ divides $t$, and $w=z^{t/n}$ for the cyclically reduced word $z$ of length $n$ whose letters read from right to left are $m_1,\dots,m_n$.
By the facts above, $z=u^j$ with $j\mid k$ and $n=j\abs u$.
Conversely, for each $j\mid k$, the relation $\approx$ with classes the residues modulo $j\abs u$ is admissible.
Indeed, in a cycle labeled by a cyclically reduced word, the two edges at a vertex $y$ can have the same label and the same direction relative to $y$ only if the letters at $y$ are inverse to each other, and this does not occur.
So the quotients with $\abs E=\abs V$ correspond bijectively to the divisors $j$ of $k$, and for each of them $\Gamma$ is a cycle with $j\abs u$ vertices.

\emph{The weight of a cycle.}
Fix $j\mid k$ and write $z=u^j=\ell'_1\cdots\ell'_n$ and $m'_i=\ell'_{n+1-i}$.
A labeling of the vertices $[0],\dots,[n-1]$ by colors $a_0,\dots,a_{n-1}$ gives a legal labeling unless some factor below vanishes.
In $\kappa_\Gamma$, each edge contributes $\pi_i(\text{color of its source},\text{color of its target})$, and the exponent of $\pi(a)$ is $v_a-\mathrm{out}_a-\mathrm{in}_a$, where $\mathrm{out}_a=\sum_i\mathrm{out}_{i,a}$ and $\mathrm{in}_a=\sum_i\mathrm{in}_{i,a}$.
Since every vertex of the cycle is an endpoint of exactly two edges, $\mathrm{out}_a+\mathrm{in}_a=2v_a$, so each vertex contributes a factor $1/\pi(\text{its color})$.
Distribute this factor to the step that leaves the vertex.
The $i$-th step of the walk goes from $[i-1]$ to $[i]$ and uses the letter $m'_i$.
If $m'_i=s_{i'}$, the edge goes from $[i-1]$ to $[i]$, and its factor with the factor $1/\pi(a_{i-1})$ is $\pi_{i'}(a_{i-1},a_i)/\pi(a_{i-1})=\Pi_{m'_i}(a_{i-1},a_i)$.
If $m'_i=s_{i'}^{-1}$, the edge goes from $[i]$ to $[i-1]$, and the factor is $\pi_{i'}(a_i,a_{i-1})/\pi(a_{i-1})=\Pi_{m'_i}(a_{i-1},a_i)$.
Hence $\kappa_\Gamma=\prod_{i=1}^n\Pi_{m'_i}(a_{i-1},a_i)$ with $a_n=a_0$.
Summing over all labelings gives $\Tr(\Pi_{m'_1}\cdots\Pi_{m'_n})=\Tr(\Pi_{\ell'_n}\cdots\Pi_{\ell'_1})=c(u^j)$.
Illegal labelings have $\kappa_\Gamma=0$, so they may be included in the sum.
\end{proof}

\begin{lemma}[Repetition bijection]\label{lem:divisors}
Let $t\ge1$.
For $\alpha\in\cyc_t$ with $\alpha=u^k$ and $u$ not a proper power, and for $j\mid k$, put $\Phi(\alpha,j)\coloneqq(u^j,k/j)$.
Then $\Phi$ is a bijection from $\{(\alpha,j):\alpha\in\cyc_t,\ j\mid k\}$ onto $\{(\beta,k'):\beta\in\cyc_m\text{ for some }m,\ mk'=t\}$, and $\Phi(\alpha,j)=(\beta,k')$ implies $\alpha=\beta^{k'}$.
\end{lemma}

\begin{proof}
If $\Phi(\alpha,j)=(\beta,k')$ then $\alpha=u^k=(u^j)^{k/j}=\beta^{k'}$ and $\beta=u^j$ is cyclically reduced of length $m=j\abs u$ with $mk'=\abs u\,k=t$.
Conversely, let $\beta\in\cyc_m$ and $mk'=t$.
Then $\alpha\coloneqq\beta^{k'}$ is cyclically reduced of length $t$.
If $u$ is the non-power root of $\beta$, say $\beta=u^j$, then $\alpha=u^{jk'}$, so $k=jk'$ and $j\mid k$.
These two maps are inverse to each other.
\end{proof}

%==============================================================
\section{Master inequalities}\label{sec:master}
%==============================================================

This section applies the polynomial method of \cite{CGTV} to the rational functions of Theorem~\ref{thm:rational}.
Theorems~\ref{thm:master} and~\ref{thm:smooth} are the analogues for the DRBM of \cite[Theorems~6.1 and~7.1]{CGTV}; in the second, we use Parseval's identity in place of the Zygmund inequality \cite[Lemma~4.4]{CGTV}, which amounts to the case $\beta=2$ there.
Only Theorems~\ref{thm:master} and~\ref{thm:smooth} are used in later sections.
Throughout, $P\in M_D(\C)\otimes\C[F_d]$ is a nonzero self-adjoint polynomial of degree $q_0\ge1$, and $K\coloneqq\norm P_{\max}>0$.
Since $S_N$ is a unitary representation, $\norm{P(S_N)}\le K$, so all eigenvalues of $P(S_N)$ lie in $[-K,K]$.
We write $\tr_{DN}$ for the normalized trace on $M_D(\C)\otimes M_N(\C)$ and $\mathcal P_q$ for the space of real polynomials of degree at most $q$.

\subsection{Tools}

We use three results from \cite{CGTV}.
Numbering refers to the published version.

\begin{lemma}[Interpolation {\cite[Lemma~4.2]{CGTV}}]\label{lem:interp}
Let $a>0$, $q\ge1$, $h\in\mathcal P_q$, and let $I\subset[0,a]$ satisfy $[0,a]\subset I+[-a/(4q^2),a/(4q^2)]$.
Then $\max_{[0,a]}\abs h\le2\sup_{x\in I}\abs{h(x)}$.
\end{lemma}

\begin{lemma}[Rational Markov inequality {\cite[Lemma~4.3]{CGTV}}]\label{lem:markov}
Let $f,g\in\mathcal P_q$, let $a>0$, and let $\rho=f/g$ be such that $c\coloneqq\sup_{x,y\in[0,a]}\abs{g(x)/g(y)}<\infty$.
Then $\max_{[0,a]}\abs{\rho^{(m)}}\le m!\,(5cq^2/a)^m\max_{[0,a]}\abs\rho$ for every integer $m\ge1$.
\end{lemma}

A linear functional $\nu$ on $C^\infty(\R)$ is a \emph{compactly supported distribution} if there are $c>0$, $k\ge0$, and $K'>0$ with $\abs{\nu(h)}\le c\max_{0\le j\le k}\max_{\abs x\le K'}\abs{h^{(j)}(x)}$ for all $h\in C^\infty(\R)$.
Its \emph{support} is the smallest closed set $S\subset\R$ such that $\nu(h)=0$ for every $h$ that vanishes on a neighborhood of $S$.

\begin{lemma}[Support and moments {\cite[Lemma~4.9]{CGTV}}]\label{lem:support}
Let $\nu$ be a compactly supported distribution and $\rho\coloneqq\limsup_{p\to\infty}\abs{\nu(x^p)}^{1/p}$.
Then $\supp\nu\subset[-\rho,\rho]$.
\end{lemma}

\subsection{Master inequality for polynomials}

\begin{theorem}[Master inequality for polynomials]\label{thm:master}
There are a constant $C\ge1$ and linear functionals $\nu_0,\nu_1,\nu_2,\dots$ on the space of real polynomials such that for all integers $q\ge1$, $m\ge1$, all $h\in\mathcal P_q$, and all admissible $N$,
\begin{equation}\label{eq:masterpoly}
 \Bigl|\E\tr_{DN}h(P(S_N))-\sum_{j=0}^{m-1}\frac{\nu_j(h)}{N^j}\Bigr|\le\frac{\bigl(Cqq_0(1+\log d)\bigr)^{4m}}{N^m}\norm h_K.
\end{equation}
Moreover $\abs{\nu_m(h)}\le\bigl(Cqq_0(1+\log d)\bigr)^{4m}\norm h_K$ for all $m\ge0$ and $h\in\mathcal P_q$, and $\nu_0(h)=\lim_{N\to\infty}\E\tr_{DN}h(P(S_N))$.
Here $C$ depends only on $d$, $\A$, $\pi$, $(\pi_i)$, and $N_0$.
\end{theorem}

\begin{proof}
Fix $q,m$ and $h\in\mathcal P_q$, and put $Q=qq_0$.
The operator $h(P(S_N))$ is a linear combination $\sum_wh_w\otimes S_N(w)$ over words $w\in F_d$ with $\abs w\le Q$ and coefficients $h_w\in M_D(\C)$ that depend on $h$ but not on $N$.
Since $\Tr S_N(e)=N$ and $\Tr S_N(w)=|\Fix(w,\sigma)|$,
\[
 \E\tr_{DN}h(P(S_N))=\tr_D(h_e)+\frac1{DN}\sum_{w\ne e}\Tr(h_w)\,\E|\Fix(w,\sigma)|.
\]

\emph{Step 1: a rational function.}
For $1\le q'\le Q$, $g_{q'}$ divides $g_Q$, because $\min(d,\lfloor q'/(j+1)\rfloor)\le\min(d,\lfloor Q/(j+1)\rfloor)$.
So by Theorem~\ref{thm:rational}, for all admissible $N\ge Q/\pi_*$,
\[
 \E\tr_{DN}h(P(S_N))=\Psi_h(1/N),\qquad\Psi_h\coloneqq\frac{f_h}{g_Q},
\]
where $f_h$ is a polynomial of degree at most $Q'\coloneqq CQ(1+\log d)$; here we use Lemma~\ref{lem:degree}, and the extra factor $1/N$ is absorbed by enlarging $C$.
Define $\nu_j(h)\coloneqq\Psi_h^{(j)}(0)/j!$.
This does not depend on $q$, because $\Psi_h$ is determined by the values $\Psi_h(1/N)$ for infinitely many $N$, so it is the same function for every admissible choice of $Q$.
Linearity in $h$ is clear.
Also $\nu_0(h)=\lim_N\E\tr_{DN}h(P(S_N))$, so $\abs{\nu_0(h)}\le\norm h_K$, and for $h=1$ we get $\Psi_1=1$, so $\nu_j(1)=0$ for $j\ge1$.

\emph{Step 2: the denominator is nearly constant.}
Let $M$ be an integer with
\[
 M\ge\frac{4\abs\A Q^2(1+\log d)}{\pi_*},\qquad M\ge\frac{2Q}{\pi_*},\qquad M\ge4N_0Q'^2,
\]
chosen with $M\le CQ^2(1+\log d)^2$.
For $x\in[0,1/M]$ and $a\in\A$, $1\le j\le Q-1$, we have $jx/\pi(a)\le Q/(M\pi_*)\le1/2$, and $-\log(1-t)\le2t$ for $t\in[0,1/2]$.
With Lemma~\ref{lem:degree},
\[
 -\log g_Q(x)\le\sum_a\sum_{j=1}^{Q-1}2d_j\cdot\frac{2jx}{\pi(a)}\le\frac{4\abs\A x}{\pi_*}\,Q\sum_jd_j\le\frac{4\abs\A Q^2(1+\log d)}{\pi_*M}\le1.
\]
Hence $e^{-1}\le g_Q(x)\le1$ for $x\in[0,1/M]$.

\emph{Step 3: interpolation and Markov.}
Let $I=\{1/N:N\text{ admissible},\ N\ge M\}$.
Consecutive admissible values $N<N+N_0$ give points of $I$ at distance $N_0/(N(N+N_0))\le N_0/M^2$, and the largest point of $I$ is within $N_0/M^2$ of $1/M$.
Since $N_0/M^2\le1/(4MQ'^2)$, Lemma~\ref{lem:interp} applies with $a=1/M$ and polynomial degree $Q'$ and gives
\[
 \max_{[0,1/M]}\abs{f_h}\le2\sup_{N}\abs{f_h(1/N)}\le2\sup_N\abs{\Psi_h(1/N)}\le2\norm h_K,
\]
where we used $g_Q\le1$, and $\abs{\Psi_h(1/N)}=\abs{\E\tr_{DN}h(P(S_N))}\le\norm h_K$.
Then $\max_{[0,1/M]}\abs{\Psi_h}\le2e\norm h_K$, by Step~2.
Lemma~\ref{lem:markov} with $c\le e$ and $a=1/M$ yields, for all $m\ge1$,
\[
 \frac{\max_{[0,1/M]}\abs{\Psi_h^{(m)}}}{m!}\le2e\,(5eQ'^2M)^m\norm h_K\le\bigl(CQ(1+\log d)\bigr)^{4m}\norm h_K,
\]
because $Q'^2M\le CQ^4(1+\log d)^4$.
This proves the bound on $\abs{\nu_m(h)}=\abs{\Psi_h^{(m)}(0)}/m!$ for $m\ge1$.

\emph{Step 4: Taylor's theorem and small $N$.}
For admissible $N\ge M$, Taylor's theorem with remainder gives \eqref{eq:masterpoly}.
For admissible $N<M$, the left side of \eqref{eq:masterpoly} is at most $\bigl(1+\sum_{j<m}(CQ(1+\log d))^{4j}N^{-j}\bigr)\norm h_K$ by the bound on $\abs{\nu_j(h)}$.
Since $1<M^m/N^m\le(CQ(1+\log d))^{4m}/N^m$, this is at most the right side of \eqref{eq:masterpoly} after enlarging $C$.
\end{proof}

\begin{remark}\label{rem:sparse}
The constant $C$ depends on $N_0$ through the interpolation in Step~3: if admissible sizes form a sparse progression, interpolation at those sizes costs a factor of $N_0$.
Whether $C$ can be made independent of $N_0$ is not clear to us.
\end{remark}

\subsection{Master inequality for smooth functions}

For a smooth function $h\colon\R\to\R$ put $\hat h(\theta)\coloneqq h(K\cos\theta)$, a smooth $2\pi$-periodic function.

\begin{theorem}[Master inequality for smooth functions]\label{thm:smooth}
The functionals $\nu_m$ of Theorem~\ref{thm:master} extend to compactly supported distributions with support in $[-K,K]$.
For all smooth $h\colon\R\to\R$, all $m\ge1$, and all admissible $N$,
\begin{equation}\label{eq:smooth}
 \Bigl|\E\tr_{DN}h(P(S_N))-\sum_{j=0}^{m-1}\frac{\nu_j(h)}{N^j}\Bigr|\le\frac{\bigl(Cq_0(1+\log d)\bigr)^{4m}}{N^m}\,\norm{\hat h^{(4m+1)}}_{L^2[0,2\pi]}.
\end{equation}
In particular $\nu_0(h)=\lim_N\E\tr_{DN}h(P(S_N))=(\tr_D\otimes\tau)(h(P(\lambda)))$, and $\supp\nu_0$ lies in the spectrum of $P(\lambda)$.
\end{theorem}

\begin{proof}
\emph{Polynomials.}
Let $h\in\mathcal P_q$ and write $h(x)=\sum_{j=0}^qa_jT_j(x/K)$, where $T_j(\cos\theta)=\cos(j\theta)$ defines the Chebyshev polynomials.
Then $\hat h(\theta)=\sum_{j=0}^qa_j\cos(j\theta)$, so $\hat h^{(4m+1)}(\theta)=-\sum_{j\ge1}a_jj^{4m+1}\sin(j\theta)$ and $\norm{\hat h^{(4m+1)}}_{L^2[0,2\pi]}^2=\pi\sum_{j\ge1}a_j^2j^{8m+2}$.
By the Cauchy--Schwarz inequality,
\begin{equation}\label{eq:fourier}
 \sum_{j\ge1}j^{4m}\abs{a_j}\le\Bigl(\sum_{j\ge1}j^{-2}\Bigr)^{1/2}\Bigl(\sum_{j\ge1}j^{8m+2}a_j^2\Bigr)^{1/2}\le\norm{\hat h^{(4m+1)}}_{L^2[0,2\pi]},
\end{equation}
since $(\pi^2/6)^{1/2}\pi^{-1/2}<1$.
Now apply Theorem~\ref{thm:master} to each $T_j(x/K)$, which has degree $j$ and satisfies $\norm{T_j(\cdot/K)}_K=1$.
The constant term contributes zero to the left side of \eqref{eq:masterpoly}, because $\E\tr_{DN}1=1=\nu_0(1)$ and $\nu_j(1)=0$ for $j\ge1$.
Hence the left side of \eqref{eq:smooth} is at most $\sum_{j\ge1}\abs{a_j}\bigl(Cjq_0(1+\log d)\bigr)^{4m}N^{-m}$, and \eqref{eq:fourier} gives \eqref{eq:smooth} for polynomials.
The same argument shows that, for $m\ge1$ and every polynomial $h$,
\[
 \abs{\nu_m(h)}\le\bigl(Cq_0(1+\log d)\bigr)^{4m}\norm{\hat h^{(4m+1)}}_{L^2[0,2\pi]}.
\]

\emph{Extension.}
By the chain rule, $\norm{\hat h^{(4m+1)}}_{L^2}\le C_{m,K}\max_{j\le4m+1}\norm{h^{(j)}}_K$.
Polynomials are dense in $C^\infty(\R)$ for the seminorms $\max_{j\le k}\norm{h^{(j)}}_K$, for each $k$: approximate $h^{(k)}$ uniformly by a polynomial and integrate $k$ times.
So each $\nu_m$ with $m\ge1$ extends uniquely to a compactly supported distribution, and $\nu_0$ extends as the integral against the spectral measure, by $\abs{\nu_0(h)}\le\norm h_K$.
Each of these extensions vanishes on functions that vanish on $[-K,K]$, so its support lies in $[-K,K]$.
For smooth $h$, choose polynomials $h_n\to h$ in all these seminorms.
Then $\E\tr_{DN}h_n(P(S_N))\to\E\tr_{DN}h(P(S_N))$ because all spectra lie in $[-K,K]$, the numbers $\nu_j(h_n)$ converge to $\nu_j(h)$, and the right side of \eqref{eq:smooth} converges as well.
This gives \eqref{eq:smooth} for $h$.

\emph{The zeroth coefficient.}
For $h=x^n$ we have $\E\tr_{DN}h(P(S_N))=\tr_D(h_e)+O(1/N)$ by the displayed formula in the proof of Theorem~\ref{thm:master}, since $\E|\Fix(w,\sigma)|=O(1)$ by Theorem~\ref{thm:firstorder}.
Here $\tr_D(h_e)=(\tr_D\otimes\tau)(P(\lambda)^n)$ because $\tau(\lambda(w))=0$ for $w\ne e$.
So $\nu_0$ and $h\mapsto(\tr_D\otimes\tau)(h(P(\lambda)))$ agree on polynomials, hence on smooth functions, and the support of the latter lies in $\spec P(\lambda)$.
\end{proof}

%==============================================================
\section{The adjacency matrix: an explicit first-order calculation}\label{sec:adjacency}
%==============================================================

In this section $P=\sum_{\ell\in\Lt}\ell$ is the adjacency polynomial, with $D=1$ and $q_0=1$.
Then $P(S_N)=A_N$, $P(\lambda)=A_\infty\coloneqq\sum_\ell\lambda(\ell)$ is the adjacency operator of the $2d$-regular tree, and $K=\norm P_{\max}=2d$.
We compute the first-order coefficient $\nu_1$ of Theorem~\ref{thm:master} explicitly, determine its support, and prove Theorem~\ref{thm:gap} and the claim of Example~\ref{ex:two}.
This section does not depend on Sections~\ref{sec:limit}--\ref{sec:completion}.
It uses Theorems~\ref{thm:master} and~\ref{thm:smooth}, Proposition~\ref{prop:cycles} and Lemma~\ref{lem:divisors}.
By Theorem~\ref{thm:smooth}, $\nu_0(h)=\tau(h(A_\infty))$ for smooth $h$.

\subsection{Moments of $\nu_1$}\label{sec:moments}

For $q\ge0$ and $w\in F_d$, let $n_q(\abs w)$ be the number of sequences $(\ell_1,\dots,\ell_q)\in\Lt^q$ with $\ell_1\cdots\ell_q=w$ in $F_d$.
This number depends only on $\abs w$, because it counts walks of length $q$ in the Cayley tree from $e$ to $w$ and the tree is distance-transitive.

\begin{lemma}\label{lem:nu1moments}
For every $q\ge1$, $\nu_1(x^q)=\sum_{w\ne e}n_q(\abs w)\,\fix(w)$, where the sum is finite since $n_q(p)=0$ for $p>q$.
\end{lemma}

\begin{proof}
Since $S_N$ is a homomorphism, $A_N^q=\sum_{(\ell_1,\dots,\ell_q)}S_N(\ell_1\cdots\ell_q)$.
Taking the normalized trace and expectation, and using $\Tr S_N(e)=N$ and $\Tr S_N(w)=|\Fix(w,\sigma)|$,
\[
 \E\tr_NA_N^q=n_q(0)+\frac1N\sum_{w\ne e}n_q(\abs w)\,\E|\Fix(w,\sigma)|.
\]
By Theorem~\ref{thm:rational} the right side equals $\Psi(1/N)$ with $\Psi(x)=n_q(0)+x\sum_{w\ne e}n_q(\abs w)f_w(x)/g_{\abs w}(x)$ for large $N$, and $\nu_1(x^q)=\Psi'(0)=\sum_{w\ne e}n_q(\abs w)f_w(0)$.
By Theorem~\ref{thm:firstorder}, $f_w(0)=\fix(w)$.
\end{proof}

Every $w\in F_d\setminus\{e\}$ is uniquely a reduced word $w=uzu^{-1}$ with $z$ cyclically reduced, where $\abs w=\abs z+2\abs u$.
Since $\fix(w)=\fix(z)$ by Theorem~\ref{thm:firstorder}, we only need to count the words $w$ with a given $z$.

\begin{lemma}\label{lem:conjcount}
Let $z\in\cyc_p$ and $m\ge0$.
The number of reduced words $u$ of length $m$ such that $uzu^{-1}$ is reduced is $1$ if $m=0$ and $(r-1)r^{m-1}$ if $m\ge1$.
\end{lemma}

\begin{proof}
Write $z=\ell_1\cdots\ell_p$.
The word $uzu^{-1}$ is reduced if and only if the last letter $\ell$ of $u$ satisfies $\ell\ne\ell_1^{-1}$ and $\ell\ne\ell_p$, which excludes two letters, because $\ell_1^{-1}\ne\ell_p$ ($z$ is cyclically reduced).
So there are $2d-2=r-1$ choices for $\ell$.
Each earlier letter of $u$ has $2d-1=r$ choices, since it only has to differ from the inverse of the next letter.
\end{proof}

For $q\ge0$ and $p\ge1$ put $n'_q(p)\coloneqq n_q(p)+\sum_{m\ge1}(r-1)r^{m-1}\,n_q(p+2m)$; since $n_q(p)=0$ for $p>q$, also $n'_q(p)=0$ for $p>q$.
Lemma~\ref{lem:nu1moments} and Lemma~\ref{lem:conjcount} give
\begin{equation}\label{eq:nu1cyc}
 \nu_1(x^q)=\sum_{p=1}^qn'_q(p)\sum_{z\in\cyc_p}\fix(z)\qquad\text{for all }q\ge1.
\end{equation}

\subsection{\texorpdfstring{The color non-backtracking matrix}{The color non-backtracking matrix}}\label{sec:cyclic}

Let $\NB$ be the matrix with rows and columns indexed by $\Lt\times\A$ and entries
\begin{equation}\label{eq:NB}
 \NB_{(\ell,a),(\ell',c)}\coloneqq\ind{\ell'\ne\ell^{-1}}\;\Pi_{\ell^{-1}}(a,c)\qquad\text{for all }\ell,\ell'\in\Lt\text{ and }a,c\in\A.
\end{equation}
Explicitly, for $\ell=s_i$ the entry is $\pi_i(c,a)/\pi(a)$, and for $\ell=s_i^{-1}$ it is $\pi_i(a,c)/\pi(a)$, whenever $\ell'\ne\ell^{-1}$.
For a single color, $\NB$ is the non-backtracking matrix of the bouquet of $d$ loops.
Every row of $\NB$ sums to $\sum_{\ell'\ne\ell^{-1}}\sum_c\Pi_{\ell^{-1}}(a,c)=2d-1=r$, so $r$ is an eigenvalue (with the eigenvector $(1,\dots,1)$) and every eigenvalue $\zeta$ satisfies $\abs\zeta\le r$.
Eigenvalues are counted with algebraic multiplicity.

\begin{lemma}\label{lem:traceB}
For every $n\ge1$, $\Tr\NB^n=\sum_{z\in\cyc_n}c(z)$.
\end{lemma}

\begin{proof}
Expanding the trace gives a sum over sequences $(\ell_1,a_1),\dots,(\ell_n,a_n)$ of $\prod_{j=1}^n\ind{\ell_{j+1}\ne\ell_j^{-1}}\Pi_{\ell_j^{-1}}(a_j,a_{j+1})$, with indices modulo $n$.
The indicators say that $\ell_1\cdots\ell_n$ is cyclically reduced.
For each such word, the sum over $a_1,\dots,a_n$ is $\Tr(\Pi_{\ell_1^{-1}}\cdots\Pi_{\ell_n^{-1}})=\Tr(\Pi_{\ell_1}^*\cdots\Pi_{\ell_n}^*)=c(\ell_1\cdots\ell_n)$ by \eqref{eq:cz}.
\end{proof}

\begin{lemma}[Cycle identity]\label{lem:cycleidentity}
For every $p\ge1$, $\displaystyle\sum_{z\in\cyc_p}\fix(z)=\sum_{n\mid p}\Tr\NB^n$.
\end{lemma}

\begin{proof}
By Proposition~\ref{prop:cycles}, $\sum_{z\in\cyc_p}\fix(z)=\sum_{(z,j)}c(u^j)$, where $z=u^k$ with $u$ not a proper power, and $j$ runs over the divisors of $k$.
By Lemma~\ref{lem:divisors} with $\Phi(z,j)=(u^j,k/j)$, this equals $\sum_{mk'=p}\sum_{\beta\in\cyc_m}c(\beta)$, which is $\sum_{m\mid p}\Tr\NB^m$ by Lemma~\ref{lem:traceB}.
\end{proof}

\subsection{The generating function}\label{sec:genfun}

Let $y=y(t)$ be the power series with $y(0)=0$ and
\begin{equation}\label{eq:y}
 y=t\,(1+ry^2).
\end{equation}
Explicitly $y(t)=(1-\sqrt{1-4rt^2})/(2rt)$; it has nonnegative coefficients.

\begin{lemma}[Walk counts]\label{lem:walkgf}
As power series in $t$, for every $p\ge0$,
\[
 \sum_{q\ge0}n_q(p)\,t^q=C_0\,y^p,\qquad C_0=\frac1{1-(r+1)ty}=\frac{1+ry^2}{1-y^2},
\]
and for every $p\ge1$,
\[
 \sum_{q\ge0}n'_q(p)\,t^q=\frac{1+ry^2}{1-ry^2}\,y^p.
\]
\end{lemma}

\begin{proof}
Consider walks on the $(r+1)$-regular tree, which is the Cayley tree.
Let $y(t)$ also denote the generating function, by number of steps, of walks from a vertex $x$ to an adjacent vertex $x'$ that visit $x'$ for the first time at their last step.
Decompose such a walk by its first step: either it goes to $x'$ at once, or it goes to one of the $r$ other neighbors $x''$ of $x$, then walks from $x''$ to $x$ and first reaches $x$ at its end, and then walks from $x$ to $x'$ and first reaches $x'$ at its end.
Hence $y=t+rty^2$, which is \eqref{eq:y}.
A walk from $e$ to a vertex at distance $p$ splits at its first visit to the target into a first-passage walk, with generating function $y^p$, and a walk from the target to itself.
A walk from a vertex to itself is a sequence of excursions, each consisting of a step to one of $r+1$ neighbors and a first-passage walk back; so its generating function is $C_0=1/(1-(r+1)ty)$.
Since $t=y/(1+ry^2)$, we get $1-(r+1)ty=1-(r+1)y^2/(1+ry^2)=(1-y^2)/(1+ry^2)$.
This proves the first formula.
By the definition of $n'_q(p)$ and Lemma~\ref{lem:conjcount},
\[
 \sum_{q}n'_q(p)t^q=C_0y^p\Bigl(1+\sum_{m\ge1}(r-1)r^{m-1}y^{2m}\Bigr)=C_0y^p\Bigl(1+\frac{(r-1)y^2}{1-ry^2}\Bigr)=C_0y^p\,\frac{1-y^2}{1-ry^2},
\]
and $C_0(1-y^2)=1+ry^2$.
\end{proof}

\begin{remark}[Relation to the literature]\label{rem:bartholdi}
The first formula of Lemma~\ref{lem:walkgf} is classical.
For $p=0$ it is the generating function of closed walks on the regular tree, computed by Kesten \cite{Kes}; Bartholdi rederives it by the same first-return decomposition \cite[\S7.3]{Bar}.
For general $p$ it is a special case of \cite[Corollary~2.6]{Bar}, which relates, in any $(r+1)$-regular graph, the series $G(t)$ of all paths between two fixed vertices to the series $F(0,t)$ of paths without backtracking.
With $u=1$ in that corollary, the relation reads $F(0,t)/(1-t^2)=G\bigl(t/(1+rt^2)\bigr)/(1+rt^2)$.
In this relation Bartholdi's variable $t$ is our $y$, and the argument $t/(1+rt^2)$ of $G$ is our variable $t=y/(1+ry^2)$.
In a tree the only path without backtracking between vertices at distance $p$ is the geodesic, so $F(0,y)=y^p$.
Hence $G=C_0y^p$ with $C_0=(1+ry^2)/(1-y^2)$, which is the first formula.
We keep the direct proof above for completeness.
The second formula of Lemma~\ref{lem:walkgf}, which combines the first with the conjugation count of Lemma~\ref{lem:conjcount}, we have not found in the literature.
\end{remark}

\begin{proposition}\label{prop:nu1gf}
As an identity of formal power series in $t$,
\[
 \sum_{q\ge1}\nu_1(x^q)\,t^q=\frac{1+ry^2}{1-ry^2}\ \sum_{m\ge1}\Tr\bigl[\NB\,y^m(I-\NB\,y^m)^{-1}\bigr],\qquad y=y(t).
\]
\end{proposition}

\begin{proof}
By \eqref{eq:nu1cyc}, Lemma~\ref{lem:walkgf}, and Lemma~\ref{lem:cycleidentity}, the left side equals
\[
 \frac{1+ry^2}{1-ry^2}\sum_{p\ge1}y^p\sum_{n\mid p}\Tr\NB^n=\frac{1+ry^2}{1-ry^2}\sum_{m,n\ge1}y^{mn}\Tr\NB^n,
\]
and $\sum_{n\ge1}\Tr(\NB y^m)^n=\Tr[\NB y^m(I-\NB y^m)^{-1}]$ as formal power series.
\end{proof}

\begin{remark}[A check]
For one color and $d=3$ (so $r=5$), $\NB$ has eigenvalues $5$, $1$ (three times), and $-1$ (twice), and the coefficient of $t^2$ on the right side is $\sum_\zeta(\zeta^2+\zeta)=30+6=36$.
This agrees with a direct count: among the $30$ reduced words of length~$2$, the $24$ non-squares have $\fix=1$ and the $6$ squares have $\fix=2$, and $24+6\cdot2=36=\nu_1(x^2)$.
\end{remark}

\subsection{The support of $\nu_1$}\label{sec:supportadj}

For $\zeta\in\C\setminus\{0\}$ put $\lambda_\zeta\coloneqq\zeta+r/\zeta$.

\begin{theorem}[First-order support for the adjacency operator]\label{thm:adjsupport}
Let $\mathcal E$ be the multiset of eigenvalues $\zeta$ of $\NB$ with $\abs\zeta>\sqrt r$.
Then every $\zeta\in\mathcal E$ is real, $\sqrt r<\abs\zeta\le r$, and
\[
 \supp\Bigl(\nu_1-\sum_{\zeta\in\mathcal E}\delta_{\lambda_\zeta}\Bigr)\subset\bigl[-2\sqrt r,2\sqrt r\bigr].
\]
Moreover $2\sqrt r<\abs{\lambda_\zeta}\le2d$ for every $\zeta\in\mathcal E$.
\end{theorem}

\begin{proof}
\emph{Step 1: the generating function as a holomorphic function.}
For $t\in\C$ let $h_t(x)=(1-tx)^{-1}$.
The function $h_t$ is smooth near $[-2d,2d]$ if $t$ is not real or $\abs t<1/(2d)$.
Since $\nu_1$ is a compactly supported distribution with support in $[-2d,2d]$ (Theorem~\ref{thm:smooth}), $\Phi(t)\coloneqq\nu_1(h_t)$ is holomorphic on this set, and $\Phi(t)=\sum_{q\ge1}\nu_1(x^q)t^q$ for small $\abs t$, since $\nu_1(1)=0$ (Theorem~\ref{thm:master}).

Let $U=\{y\in\C:\abs y<r^{-1/2}\}$ and $t(y)=y/(1+ry^2)$.
On $U$ the denominator $1+ry^2$ does not vanish, and $t'(y)=(1-ry^2)/(1+ry^2)^2\ne0$.
Moreover $t(y)$ is real for $y\in U$ if and only if $y$ is real, because $1/t(y)=1/y+ry$ has imaginary part $\operatorname{Im}y\,(r-1/\abs y^2)$, and $r-1/\abs y^2<0$ on $U$.
Let $U^\pm=U\cap\{\pm\operatorname{Im}y>0\}$; then $t(U^\pm)$ consists of nonreal numbers.
Let
\[
 \mathcal R(y)\coloneqq\frac{1+ry^2}{1-ry^2}\sum_{m\ge1}\Tr\bigl[\NB y^m(I-\NB y^m)^{-1}\bigr],
\]
which by Proposition~\ref{prop:nu1gf} satisfies $\Phi(t(y))=\mathcal R(y)$ as power series in $y$.

\emph{Step 2: $\mathcal R$ is meromorphic on $U$.}
The prefactor is holomorphic on $U$.
The term of index $m$ equals $\sum_{\zeta}\zeta y^m/(1-\zeta y^m)$ over the eigenvalues $\zeta$ of $\NB$, with algebraic multiplicity.
For $m\ge2$ it has no poles in $U$, because a pole needs $\abs y^m=1/\abs\zeta\ge1/r$, that is $\abs y\ge r^{-1/m}\ge r^{-1/2}$.
For $\abs y\le\rho'<r^{-1/2}$ the terms are bounded by $r\abs y^m/(1-r\abs y^m)\le Cr^{1-m/2}(\rho'\sqrt r)^m$, so the sum over $m\ge2$ converges uniformly on compact subsets of $U$.
The term with $m=1$ is $\sum_\zeta\zeta y/(1-\zeta y)$, which has a simple pole at $y=1/\zeta$ for each eigenvalue $\zeta$ with $\abs\zeta>\sqrt r$, and no other poles in $U$.

\emph{Step 3: exterior eigenvalues are real.}
The functions $\Phi\circ t$ and $\mathcal R$ are holomorphic on the connected sets $U^\pm$ (the first because $t(U^\pm)$ consists of nonreal numbers) except for the poles of $\mathcal R$, and they agree near $y=0$.
Hence $\Phi\circ t=\mathcal R$ on $U^\pm$ minus the poles of $\mathcal R$, and since $\Phi\circ t$ is holomorphic on $U^\pm$, $\mathcal R$ has no poles in $U^\pm$.
Let $\zeta$ be an eigenvalue of $\NB$ with $\abs\zeta>\sqrt r$ and suppose that $\zeta$ is not real.
Then $1/\zeta\in U^+\cup U^-$, and the residue of $\mathcal R$ at $1/\zeta$ is $-\frac{k_\zeta}{\zeta}\cdot\frac{1+r/\zeta^2}{1-r/\zeta^2}$, where $k_\zeta\ge1$ is the algebraic multiplicity of $\zeta$.
Indeed, near $1/\zeta$ only the $m=1$ term for the eigenvalue $\zeta$ is singular, its singular part is $k_\zeta/(1-\zeta y)=-(k_\zeta/\zeta)/(y-1/\zeta)$, and the prefactor $\frac{1+ry^2}{1-ry^2}$ is holomorphic at $1/\zeta$.
This residue is nonzero because $\zeta\ne0$ and $\zeta^2\ne\pm r$.
This contradicts the absence of poles.
So every $\zeta\in\mathcal E$ is real.

\emph{Step 4: removing the atoms.}
Let $\nu\coloneqq\nu_1-\sum_{\zeta\in\mathcal E}\delta_{\lambda_\zeta}$, a compactly supported distribution.
For $\zeta\in\mathcal E$ and $t=t(y)$,
\[
 \sum_{q\ge1}\lambda_\zeta^qt^q=\frac{\lambda_\zeta t}{1-\lambda_\zeta t}=\frac{\lambda_\zeta\,y}{(1-\zeta y)(1-(r/\zeta)y)},
\]
because $1-\lambda_\zeta t=(1-\zeta y)(1-(r/\zeta)y)/(1+ry^2)$.
This is a rational function of $y$ with poles at $y=1/\zeta$ and $y=\zeta/r$.
The second pole lies outside $U$, since $\abs\zeta/r\ge r^{-1/2}$.
At $y=1/\zeta$ the coefficient of $(1-\zeta y)^{-1}$ is $\lambda_\zeta/(\zeta(1-r/\zeta^2))=(1+r/\zeta^2)/(1-r/\zeta^2)$.
The function $\mathcal R$ has the same coefficient at the same pole, with multiplicity: it comes from $\frac{1+ry^2}{1-ry^2}\cdot\frac{\zeta y}{1-\zeta y}$ at $y=1/\zeta$.
Therefore $\mathcal R(y)-\sum_{\zeta\in\mathcal E}\lambda_\zeta y/\bigl((1-\zeta y)(1-(r/\zeta)y)\bigr)$ has no poles in $U$, so it is holomorphic on $U$.
This function is the generating function $\sum_{q\ge1}\nu(x^q)t^q$ composed with $t(y)$.

\emph{Step 5: growth of the moments.}
The series $y(t)$ has nonnegative coefficients and radius of convergence $1/(2\sqrt r)$, and $y(1/(2\sqrt r))=r^{-1/2}$.
So $\abs{y(t)}\le y(\abs t)<r^{-1/2}$ for $\abs t<1/(2\sqrt r)$, and $t\mapsto\sum_{q\ge1}\nu(x^q)t^q$ is holomorphic on this disk, being the composition of a holomorphic function on $U$ with $y(t)$.
By Cauchy's estimate, $\limsup_q\abs{\nu(x^q)}^{1/q}\le2\sqrt r$.
Lemma~\ref{lem:support} gives $\supp\nu\subset[-2\sqrt r,2\sqrt r]$.
Finally, $\sqrt r<\abs\zeta\le r$ implies $2\sqrt r<\abs{\zeta+r/\zeta}=\abs\zeta+r/\abs\zeta\le r+1=2d$, since $t\mapsto t+r/t$ increases on $[\sqrt r,\infty)$.
\end{proof}

\begin{remark}[Relation to the physics literature]\label{rem:MPL}
For a single color, the Cauchy transform of $\nu_1$ is the $O(1/N)$ correction to the averaged resolvent of the random regular graph.
For the uniform ensemble of simple regular graphs, Metz, Parisi, and Leuzzi~\cite{MPL} computed this correction by the replica method, as a series over loops of all lengths; their answer includes the contribution of the isolated eigenvalue and the correction to the continuous part of the spectrum.
This corresponds to Proposition~\ref{prop:nu1gf} and Theorem~\ref{thm:adjsupport} here.
The first-order coefficient depends on the ensemble, since loops and multiple edges are allowed in the permutation model, so the formulas are not literally the same; we have not compared them.
\end{remark}

\subsection{The second eigenvalue}\label{sec:gapproof}

The multiset $\mathcal E$ contains the eigenvalue $r$ (since $r>\sqrt r$), with $\lambda_r=2d$.
Let $\mathcal E^\circ$ be $\mathcal E$ with one copy of $r$ removed, and put
\begin{equation}\label{eq:R1}
 R_1\coloneqq\max\Bigl(\{2\sqrt r\}\cup\{\abs{\lambda_\zeta}:\zeta\in\mathcal E^\circ\}\Bigr).
\end{equation}
Only one copy is removed, because further copies of $r$ correspond to eigenvectors that need not be constant.

\begin{corollary}[Theorem~\ref{thm:gap}]\label{cor:gap}
For every $\eps>0$, $\Prob(\norm{A_N^\circ}\ge R_1+\eps)=O_\eps(1/N)$.
\end{corollary}

\begin{proof}
For smooth $h$, the constant vector is an eigenvector of $A_N$ with eigenvalue $2d$.
Hence $\E\Tr h(A_N^\circ)=N\,\E\tr_Nh(A_N)-h(2d)$, and by Theorem~\ref{thm:smooth} with $m=2$,
\[
 \frac1N\E\Tr h(A_N^\circ)=\nu_0(h)+\frac{\nu_1^\circ(h)}N+O_h(N^{-2}),\qquad\nu_1^\circ(h)\coloneqq\nu_1(h)-h(2d).
\]
Since $\delta_{\lambda_r}=\delta_{2d}$, Theorem~\ref{thm:adjsupport} gives $\supp\bigl(\nu_1^\circ-\sum_{\zeta\in\mathcal E^\circ}\delta_{\lambda_\zeta}\bigr)\subset[-2\sqrt r,2\sqrt r]$, so $\supp\nu_1^\circ\subset[-R_1,R_1]$.
Also $\supp\nu_0\subset\spec A_\infty=[-2\sqrt r,2\sqrt r]$.
Choose a smooth $h\colon\R\to[0,1]$ with $h(x)=0$ for $\abs x\le R_1+\eps/3$ and $h(x)=1$ for $\abs x\ge R_1+2\eps/3$.
Then $\nu_0(h)=\nu_1^\circ(h)=0$, so $\E\Tr h(A_N^\circ)=O_\eps(1/N)$.
If $\norm{A_N^\circ}\ge R_1+\eps$, then $A_N^\circ$ has an eigenvalue $x$ with $\abs x\ge R_1+\eps$, so $\Tr h(A_N^\circ)\ge1$.
Markov's inequality completes the proof.
\end{proof}

For a single color, $\NB$ has the eigenvalues $r$, $1$ (with multiplicity $d$), and $-1$ (with multiplicity $d-1$), so $\mathcal E^\circ=\varnothing$ and $R_1=2\sqrt r$.
This recovers Friedman's theorem, with the tail bound $O(1/N)$ of \cite[Theorem~3.4]{CGTV}.

\begin{proposition}[Example~\ref{ex:two}]\label{prop:twoblocks}
In Example~\ref{ex:two}, $R_1=2\sqrt r$ if $\abs\theta\le r^{-1/2}$, and $R_1=r\abs\theta+1/\abs\theta$ if $\abs\theta>r^{-1/2}$.
\end{proposition}

\begin{proof}
Here $\pi(a)=1/2$, and all $\Pi_\ell$ equal the matrix $\Pi=\frac12\begin{pmatrix}1+\theta&1-\theta\\1-\theta&1+\theta\end{pmatrix}$, which is symmetric with eigenvalues $1$ and $\theta$.
So $\Pi_{\ell^{-1}}=\Pi$ and $\NB=M\otimes\Pi$, where $M_{\ell,\ell'}=\ind{\ell'\ne\ell^{-1}}$.
Write $M=J-\Sigma$, where $J$ is the all-ones matrix and $\Sigma$ the permutation matrix of $\ell\mapsto\ell^{-1}$.
Then $J\Sigma=\Sigma J=J$, so $M$ acts on $(1,\dots,1)$ as $2d-1=r$, and on the orthogonal complement as $-\Sigma$.
The involution $\Sigma$ has eigenvalue $1$ with multiplicity $d$ (one for the all-ones vector) and $-1$ with multiplicity $d$.
So $M$ has eigenvalues $r$ (once), $-1$ ($d-1$ times), and $1$ ($d$ times).
The eigenvalues of $\NB$ are the products of an eigenvalue of $M$ with $1$ or $\theta$: namely $r$, $r\theta$, $\pm1$, and $\pm\theta$.
Since $r>1$ gives $\sqrt r>1$, the only eigenvalues that can have modulus above $\sqrt r$ are $r$ and $r\theta$.
Thus $\mathcal E^\circ=\{r\theta\}$ if $r\abs\theta>\sqrt r$, that is, $\abs\theta>r^{-1/2}$, and $\mathcal E^\circ=\varnothing$ otherwise.
In the first case $\abs{\lambda_{r\theta}}=\abs{r\theta+1/\theta}=r\abs\theta+1/\abs\theta>2\sqrt r$.
\end{proof}

%==============================================================
\section{The limiting representation}\label{sec:limit}
%==============================================================

\subsection{The Markov labeling of the tree}

Let $\xi\colon F_d\to\A$ be a labeling of the vertices of the Cayley tree, whose edges are the pairs $\{x,s_ix\}$ with label $i$.
Let $\mu$ be the probability measure on $\A^{F_d}$ with the following finite-dimensional marginals: for every finite connected set $T_0\subset F_d$ and every $\eta\colon T_0\to\A$,
\begin{equation}\label{eq:mu}
 \mu(\xi|_{T_0}=\eta)=\frac{\prod_{\{x,s_ix\}\subset T_0}\pi_i\bigl(\eta(x),\eta(s_ix)\bigr)}{\prod_{x\in T_0}\pi(\eta(x))^{\deg_{T_0}(x)-1}}.
\end{equation}
Here $\deg_{T_0}(x)$ is the number of edges at $x$ inside $T_0$.
Adding a leaf $y$ to $x$ multiplies the right side by $\pi_i(\eta(x),\eta(y))/\pi(\eta(x))$ or $\pi_i(\eta(y),\eta(x))/\pi(\eta(x))$, and these sum over $\eta(y)$ to $1$ by \eqref{eq:marginals}.
So the marginals are consistent, and $\mu$ exists by Kolmogorov's theorem.
Equivalently, $\xi$ is a tree-indexed Markov chain: $\xi(e)$ has law $\pi$, and along an edge from $x$ to $\ell x$ the label moves from $a$ to $c$ with probability $\Pi_\ell(a,c)$.
In particular, along every self-avoiding path in the tree the labels form a Markov chain with these transition matrices.
For $g\in F_d$ let $\xi_g(h)\coloneqq\xi(hg)$.
Since right multiplication maps edges to edges with the same label, \eqref{eq:mu} shows that $\mu$ is invariant under $\xi\mapsto\xi_g$.

\subsection{The Koopman representation}

For $g\in F_d$ and $f\in L^2(\mu)$ put $(\kappa(g)f)(\xi)\coloneqq f(\xi_{g^{-1}})$.
Because $(\xi_a)_b=\xi_{ba}$, $\kappa$ is a unitary representation of $F_d$.
The constants form an invariant line, and $\kappa^0$ denotes the restriction of $\kappa$ to the orthogonal complement $L^2_0(\mu)$ of the constants.
For a polynomial $P$, $P(\kappa)$ acts on $\C^D\otimes L^2(\mu)$ and $P(\kappa^0)$ on $\C^D\otimes L^2_0(\mu)$.
Theorem~\ref{thm:main} asserts strong convergence of $U_N$ to $\lambda\oplus\kappa^0$.
Sections~\ref{sec:reduction}--\ref{sec:cauchy} prove the upper bound for linear polynomials; Section~\ref{sec:completion} deduces the upper bound for all polynomials and proves the lower bound.

\begin{remark}[When is $\norm{P(\lambda\oplus\kappa^0)}=\norm{P(\kappa^0)}$?]\label{rem:free}
Since the norm of a direct sum is the maximum,
$\norm{P(\lambda\oplus\kappa^0)}=\max\{\norm{P(\lambda)},\norm{P(\kappa^0)}\}$.
So $\norm{P(\lambda\oplus\kappa^0)}=\norm{P(\kappa^0)}$ for all $D$ and all
$P\in M_D(\C)\otimes\C[F_d]$ if and only if $\norm{P(\lambda)}\le\norm{P(\kappa^0)}$ for all such $P$.
This is the statement that $\lambda$ is weakly contained in $\kappa^0$: weak containment
is equivalent to the inclusion $\ker\kappa^0\subseteq\ker\lambda$ of kernels in $C^*(F_d)$,
and a $*$-homomorphism of $C^*$-algebras is contractive on matrices over its domain
(see \cite[Appendix~F]{BdlHV}).

We claim that this holds if the action of $F_d$ on $(\A^{F_d},\mu)$ by $g\cdot\xi=\xi_{g^{-1}}$,
which defines $\kappa$, is essentially free.
Indeed, let $\mathrm{Ber}$ be the Bernoulli shift of $F_d$ with base space $[0,1]$ and Lebesgue measure.
\begin{enumerate}
\item By Abért and Weiss \cite[Theorem~1]{AW}, $\mathrm{Ber}$ is weakly contained in every free
measure-preserving action of the countably infinite group $F_d$.
\item Weak containment of actions implies weak containment of the Koopman representations
on the mean-zero functions \cite[p.~67]{Kec10}; see also \cite[Proposition~4.1]{BK}.
Hence $\kappa^0_{\mathrm{Ber}}\prec\kappa^0$.
\item The representation $\kappa^0_{\mathrm{Ber}}$ is a multiple of $\lambda$.
Let $(\varphi_j)_{j\ge0}$ be an orthonormal basis of $L^2[0,1]$ with $\varphi_0=1$.
The products $\prod_{h\in F}\varphi_{j_h}(\xi(h))$, over nonempty finite $F\subset F_d$ and
indices $j_h\ge1$, form an orthonormal basis of $L^2_0([0,1]^{F_d})$, and $F_d$ permutes
this basis.
If $g$ fixes such a basis vector, then $gF=F$, so $g$ permutes the finite set $F$, so
$g^{n}$ fixes every point of $F$ for $n=\abs F!$, hence $g^n=e$, hence $g=e$ because $F_d$ is
torsion-free.
So $F_d$ acts freely on the basis, and $\kappa^0_{\mathrm{Ber}}$ is unitarily equivalent to
$\ell^2(F_d)\otimes\ell^2(\text{orbits})$, a multiple of $\lambda$.
\end{enumerate}
Therefore $\lambda\prec\kappa^0_{\mathrm{Ber}}\prec\kappa^0$, and
$\norm{P(\lambda\oplus\kappa^0)}=\norm{P(\kappa^0)}$ for all $P$.

Without essential freeness the equality can fail.
For one color, $\kappa^0=0$ and the left side is $\norm{P(\lambda)}$.
More generally, if $\mu$ has finite support, then $\kappa^0$ acts on a finite-dimensional
space, so $\kappa^0$ cannot weakly contain $\lambda$.
\end{remark}

\begin{remark}
The correction $\nu_1$ is not a Koopman trace: its cycle terms $c(\alpha)$ are traces around cycles, and they need not equal matrix coefficients of $\kappa$.
Section~\ref{sec:cauchy} separates the contribution of the color structure (a finite determinant) from that of repeated cycles (an analytic series), and controls them by different arguments.
\end{remark}

%==============================================================
\section{Reduction to the support of the first-order coefficient}\label{sec:reduction}
%==============================================================

In Sections~\ref{sec:reduction}--\ref{sec:cauchy}, $P=P_0\otimes e+\sum_{\ell\in\Lt}P_\ell\otimes\ell$ is a nonzero self-adjoint linear polynomial, with $P_0=P_0^*$ and $P_{\ell^{-1}}=P_\ell^*$.
Put $K=\norm P_{\max}$, $R_*\coloneqq\norm{P(\lambda)}$, $R\coloneqq\norm{P(\lambda\oplus\kappa^0)}=\max\{R_*,\norm{P(\kappa^0)}\}$, and $P_{\rm triv}\coloneqq P_0+\sum_\ell P_\ell\in M_D(\C)$.
Note that $P(S_N)$ acts on $\C^D\otimes\C^N$ and $P_{\rm triv}$ is its restriction to $\C^D\otimes\one$.
By Theorem~\ref{thm:smooth}, for smooth $h$,
\[
 \E\tr_{DN}h(P(S_N))=\nu_0(h)+\frac{\nu_1(h)}N+O_h(N^{-2}),\qquad \supp\nu_j\subset[-K,K],
\]
and $\nu_0(h)=(\tr_D\otimes\tau)(h(P(\lambda)))$.
Since $\Tr$ on $\C^D\otimes\one^\perp$ equals $\Tr$ on $\C^D\otimes\C^N$ minus $\Tr_Dh(P_{\rm triv})$, we get
\begin{equation}\label{eq:perp}
 \frac1{DN}\E\Tr h(P(U_N))=\nu_0(h)+\frac{\nu_1^\circ(h)}N+O_h(N^{-2}),\qquad\nu_1^\circ(h)\coloneqq\nu_1(h)-\tr_Dh(P_{\rm triv}).
\end{equation}

\begin{proposition}[First-order support]\label{prop:support}
$\supp\nu_1^\circ\subset[-R,R]$.
\end{proposition}

Sections~\ref{sec:cavity}--\ref{sec:cauchy} prove Proposition~\ref{prop:support}.
Here we deduce the tail bound from it.

\begin{theorem}[Tail bound for linear polynomials]\label{thm:linear}
For every $\eps>0$, $\Prob(\norm{P(U_N)}\ge R+\eps)=O_{P,\eps}(1/N)$.
\end{theorem}

\begin{proof}
Choose a smooth $h\colon\R\to[0,1]$ with $h=0$ on $[-R-\eps/3,R+\eps/3]$ and $h=1$ outside $(-R-2\eps/3,R+2\eps/3)$.
Since $\supp\nu_0\subset[-R_*,R_*]$ and $\supp\nu_1^\circ\subset[-R,R]$ (Proposition~\ref{prop:support}), $\nu_0(h)=\nu_1^\circ(h)=0$, so \eqref{eq:perp} gives $\E\Tr h(P(U_N))=O(1/N)$.
All eigenvalues of $P(U_N)$ lie in $[-K,K]$, and $h\ge0$.
If $\norm{P(U_N)}\ge R+\eps$ then $P(U_N)$ has an eigenvalue where $h=1$, so $\Tr h(P(U_N))\ge1$.
Markov's inequality finishes the proof.
\end{proof}

\begin{theorem}[Dependence on $\eps$]\label{thm:linearquant}
There is a constant $C\ge1$ depending only on $d$, $\A$, $\pi$, $(\pi_i)$, and $N_0$ such that, for every self-adjoint linear polynomial $P$ with $D\times D$ matrix coefficients, every $0<\eps<K-R$, and every admissible $N$,
\[
 \Prob\bigl(\norm{P(U_N)}\ge R+\eps\bigr)\le\frac{CD\,(1+\log d)^8}{N}\Bigl(\frac K\eps\Bigr)^{9}.
\]
\end{theorem}

\begin{proof}
Fix a smooth $H\colon\R\to[0,1]$ with $H=0$ on $(-\infty,0]$ and $H=1$ on $[1,\infty)$, and put $h(x)=H\bigl(3(\abs x-R-\eps/3)/\eps\bigr)$.
This is the function used in the proof of Theorem~\ref{thm:linear}, and $\norm{h^{(i)}}_\infty\le C_i\eps^{-i}$ with $C_i$ depending only on $H$.
By the chain rule (Fa\`a di Bruno), $\hat h^{(9)}$ is a sum of terms $h^{(i)}(K\cos\theta)$, $1\le i\le9$, multiplied by products of derivatives of $K\cos\theta$, which are bounded by $K^i$ in total.
Since $\eps<K$, this gives $\norm{\hat h^{(9)}}_{L^2[0,2\pi]}\le C_*(K/\eps)^9$ with $C_*$ depending only on $H$.
By Theorem~\ref{thm:smooth} with $m=2$ and $q_0=1$, together with \eqref{eq:perp} and $\nu_0(h)=\nu_1^\circ(h)=0$,
\[
 \E\Tr h(P(U_N))=DN\Bigl(\E\tr_{DN}h(P(S_N))-\nu_0(h)-\frac{\nu_1(h)}N\Bigr)\le DN\,\frac{(C(1+\log d))^8}{N^2}\,\norm{\hat h^{(9)}}_{L^2}.
\]
Here the term $\Tr_Dh(P_{\rm triv})$ vanishes because $h=0$ on the spectrum of $P_{\rm triv}$, which lies in $[-R,R]$.
As in the proof of Theorem~\ref{thm:linear}, Markov's inequality gives $\Prob(\norm{P(U_N)}\ge R+\eps)\le\E\Tr h(P(U_N))$.
\end{proof}

%==============================================================
\section{Resolvent weights and the population operator}\label{sec:cavity}
%==============================================================

\subsection{Green function and weights}

Let $\Omega_*\coloneqq\C\setminus[-R_*,R_*]$ and $G(z)\coloneqq(z-P(\lambda))^{-1}$ on $\C^D\otimes\ell^2(F_d)$.
For $g,g'\in F_d$ let $G_{gg'}(z)\in M_D(\C)$ be the block with $\langle\mathbf v,G_{gg'}\mathbf v'\rangle=\langle\mathbf v\otimes\delta_g,G\,\mathbf v'\otimes\delta_{g'}\rangle$ for all $\mathbf v,\mathbf v'\in\C^D$.
For $\ell\in\Lt$ put
\begin{equation}\label{eq:weights}
 W_\ell(z)\coloneqq G_{ee}(z)^{-1}G_{e,\ell^{-1}}(z)\qquad(z\in\Omega_*).
\end{equation}
For a word $\alpha=\ell_1\cdots\ell_m$ put $W_\alpha(z)\coloneqq W_{\ell_1}(z)\cdots W_{\ell_m}(z)$.

\begin{lemma}\label{lem:weights}
\begin{enumerate}
\item[(a)] For $z\in\Omega_*$, $G_{ee}(z)$ is invertible; so the $W_\ell$ are holomorphic on $\Omega_*$.
\item[(b)] $W_\ell(z)=P_\ell/z+O(z^{-2})$ as $z\to\infty$.
\end{enumerate}
\end{lemma}

\begin{proof}
(a) Since $P(\lambda)$ is self-adjoint, $G(z)^*=(\bar z-P(\lambda))^{-1}$, and the resolvent identity gives
\begin{align*}
 G(z)-G(z)^*&=(z-P(\lambda))^{-1}-(\bar z-P(\lambda))^{-1}\\
 &=(z-P(\lambda))^{-1}\bigl[(\bar z-P(\lambda))-(z-P(\lambda))\bigr](\bar z-P(\lambda))^{-1}\\
 &=(\bar z-z)\,G(z)\,G(z)^*.
\end{align*}
Let $\mathbf v\in\C^D$ and $u=\mathbf v\otimes\delta_e$.
Then $\operatorname{Im}\langle\mathbf v,G_{ee}\mathbf v\rangle=\operatorname{Im}\langle u,G(z)u\rangle=\frac1{2i}\langle u,(G(z)-G(z)^*)u\rangle=-\operatorname{Im}z\,\norm{G(z)^*u}^2=-\operatorname{Im}z\,\norm{G(z)u}^2$, where the last equality holds because $G(z)$ and $G(z)^*$ commute, both being functions of $P(\lambda)$.
So if $z\notin\R$ and $\mathbf v\ne0$, then $\operatorname{Im}\langle\mathbf v,G_{ee}\mathbf v\rangle\ne0$, because $G(z)$ is injective and $u\ne0$.
If $z>R_*$ then $z-P(\lambda)\ge z-R_*>0$, so $G_{ee}$ is positive definite; if $z<-R_*$ it is negative definite.
(b) Expand $G=\sum_{n\ge0}P(\lambda)^nz^{-n-1}$.
The block $(e,e)$ of $P(\lambda)$ is $P_0$, and the block $(e,\ell^{-1})$ is $P_\ell$, since $\lambda(\ell)\delta_{\ell^{-1}}=\delta_e$.
So $G_{ee}=z^{-1}+O(z^{-2})$ and $G_{e,\ell^{-1}}=P_\ell z^{-2}+O(z^{-3})$.
\end{proof}

Fix $z_0>K$ so large that $\norm{W_\ell(z)}\le1/(4d)$ for all $\ell$ and all $\abs z>z_0$.

\subsection{Weighted non-backtracking operators}\label{sec:operators2}

Let $X$ be a unitary representation of $F_d$ on a Hilbert space $\mathcal H$.
For $z\in\Omega_*$, the operator $B_z(X)$ on $\C^D\otimes\mathcal H\otimes\C^\Lt$ is defined by
\begin{equation}\label{eq:Bz}
 (B_z(X)f)_\ell\coloneqq\sum_{\ell'\ne\ell^{-1}}\bigl(W_{\ell'}(z)\otimes X(\ell)\bigr)f_{\ell'}\qquad\text{for all }\ell\in\Lt,\ f=(f_\ell)_{\ell\in\Lt}.
\end{equation}
Iterating, the block of $B_z(X)^m$ from the input coordinate $i_m$ to the output coordinate $i_0$ is $\sum W_{i_1}\cdots W_{i_m}\otimes X(i_0)\cdots X(i_{m-1})$, summed over $i_1,\dots,i_{m-1}$ with $i_{l+1}\ne i_l^{-1}$ for $0\le l<m$.
If $X$ acts on a finite-dimensional space, then taking the trace gives, for $t\ge1$,
\begin{equation}\label{eq:traceB}
 \Tr B_z(X)^t=\sum_{\alpha\in\cyc_t}\Tr\bigl(W_\alpha(z)\bigr)\,\Tr X(\alpha).
\end{equation}
Indeed, closing the sequence $(i_0,\dots,i_t)$ with $i_t=i_0$ and putting $(\ell_1,\dots,\ell_t)=(i_0,\dots,i_{t-1})$ gives a cyclically reduced word $\alpha$, the matrix factor $W_{\ell_2}\cdots W_{\ell_t}W_{\ell_1}$ has the same trace as $W_\alpha$, and the group factor is $X(\alpha)$.

We use two facts from Bordenave and Collins \cite{BC}, stated for the weights \eqref{eq:weights}.
\begin{enumerate}
\item[(F1)] For all $z\in\Omega_*$ and all unitary representations $X$: $I-B_z(X)$ is invertible if and only if $z-P(X)$ is invertible.
\item[(F2)] For all $z\in\Omega_*$: $\rad B_z(\lambda)<1$.
\end{enumerate}
These are \cite[Proposition~10 and Theorem~12(i)]{BC}, with the convention that the coefficient $P_\ell$ in the root row of $P(\lambda)$ leads to the neighbor $\ell^{-1}$.
In \cite{BC} these are stated for operators $S_i$ that permute a countable set, but the proofs use only the relations $S_{i^*}=S_i^*=S_i^{-1}$.
Proposition~9 there is an algebraic identity relating the spectrum of the non-backtracking operator to that of an operator $A_\lambda$ built from the same coefficients, and the proof of Proposition~10 identifies $A_1$ with $(A-\mu)(G_{oo}\otimes1)$ by means of the cavity identities of Lemma~11 there.
So both facts apply verbatim to an arbitrary unitary representation $X$, which is the generality in which we use them (for instance for the Koopman representation $\kappa^0$).
Neither fact is a probabilistic estimate.
The following determinant identity is the finite-dimensional counterpart of the identification of $A_1$ in the proof of \cite[Proposition~10]{BC}; we give a self-contained proof, including the cavity identities, in our conventions.

\begin{lemma}[Ihara--Bass identity]\label{lem:IB}
Let $X$ be a unitary representation on $\C^n$, and $\abs z>z_0$.
Then $\det(I-B_z(X))=\det(z-P(X))\,\Delta(z)^n$, where $\Delta(z)\coloneqq\det G_{ee}(z)\prod_{i=1}^d\det\bigl(I-W_{s_i^{-1}}(z)W_{s_i}(z)\bigr)$.
\end{lemma}

\begin{proof}
Throughout, $\abs z>z_0$, so every inverse below exists: for the matrices $I-W_{\ell^{-1}}W_\ell$ by a Neumann series, and for the Green function blocks by Lemma~\ref{lem:weights}(a).
We write operators on $\C^D\otimes\C^n\otimes\C^\Lt$ as $2d\times2d$ matrices of blocks, with rows and columns indexed by letters; each block is an operator on $\C^D\otimes\C^n$.

\emph{Step 1: the blocks of the operators in the proof.}
Let $\mathbf D$ and $\mathbf W$ be the block diagonal operators whose $(\ell,\ell)$ blocks are $1\otimes X(\ell)$ and $W_\ell\otimes1$.
Let $\mathbf Q$ be the operator with blocks $\mathbf Q_{\ell,\ell'}=\delta_{\ell',\ell^{-1}}I$; it swaps the coordinates $\ell$ and $\ell^{-1}$.
Let $\mathbf e$ be the column of $2d$ identity blocks, and $\mathbf R$ the row of blocks $(W_{\ell'}\otimes1)_{\ell'\in\Lt}$, so that $\mathbf Rf=\sum_{\ell'}(W_{\ell'}\otimes1)f_{\ell'}$ and $(\mathbf eu)_\ell=u$.
Multiplying blocks, for all $\ell,\ell'\in\Lt$,
\[
 (\mathbf D\mathbf Q\mathbf W)_{\ell,\ell'}=\delta_{\ell',\ell^{-1}}\,W_{\ell^{-1}}\otimes X(\ell),\qquad
 (\mathbf e\mathbf R)_{\ell,\ell'}=W_{\ell'}\otimes1,\qquad
 (\mathbf D\mathbf e\mathbf R)_{\ell,\ell'}=W_{\ell'}\otimes X(\ell).
\]
Hence $\mathbf D\mathbf e\mathbf R-\mathbf D\mathbf Q\mathbf W$ has $(\ell,\ell')$ block $W_{\ell'}\otimes X(\ell)$ for $\ell'\ne\ell^{-1}$ and $0$ for $\ell'=\ell^{-1}$.
This is the definition \eqref{eq:Bz} of $B_z(X)$, so
\begin{equation}\label{eq:IBsplit}
 I-B_z(X)=T-\mathbf D\mathbf e\mathbf R,\qquad T\coloneqq I+\mathbf D\mathbf Q\mathbf W.
\end{equation}

\emph{Step 2: $\det T$.}
The blocks of $T$ are $I$ on the diagonal, $W_{\ell^{-1}}\otimes X(\ell)$ at position $(\ell,\ell^{-1})$, and $0$ elsewhere.
So $T$ is block diagonal for the decomposition of $\Lt$ into the $d$ pairs $\{s_i,s_i^{-1}\}$.
For the pair with $s=s_i$, the block is
\[
 M=\begin{pmatrix}I&\mathsf b\\C&I\end{pmatrix},\qquad \mathsf b=W_{s^{-1}}\otimes X(s),\quad \mathsf c=W_s\otimes X(s)^{-1}.
\]
Multiplying on the left by $\begin{pmatrix}I&0\\-\mathsf c&I\end{pmatrix}$, which has determinant $1$, gives $\begin{pmatrix}I&\mathsf b\\0&I-CB\end{pmatrix}$, so $\det M=\det(I-CB)=\det(I-BC)$.
The matrices $W$ act on $\C^D$ and the matrices $X$ on $\C^n$, so $BC=(W_{s^{-1}}W_s)\otimes(X(s)X(s)^{-1})=\omega_s\otimes1_n$, where $\omega_\ell\coloneqq W_{\ell^{-1}}W_\ell$.
Therefore $\det M=\det\bigl((I-\omega_s)\otimes1_n\bigr)=\det(I_D-\omega_s)^n$, and
\[
 \det T=\prod_{i=1}^d\det\bigl(I_D-W_{s_i^{-1}}W_{s_i}\bigr)^n.
\]
In particular $T$ is invertible.

\emph{Step 3: Schur complement.}
By \eqref{eq:IBsplit}, the matrix determinant lemma, and $\det(I-UV)=\det(I-VU)$ with $U=T^{-1}\mathbf D\mathbf e$ and $V=\mathbf R$,
\[
 \det(I-B_z(X))=\det T\cdot\det\bigl(I-T^{-1}\mathbf D\mathbf e\mathbf R\bigr)=\det T\cdot\det S,\qquad S\coloneqq I-\mathbf R\,T^{-1}\mathbf D\mathbf e.
\]
Here $S$ acts on $\C^D\otimes\C^n$.

\emph{Step 4: computing $S$ from the blocks.}
Fix $s=s_i$ and a vector $u\in\C^D\otimes\C^n$.
Then $(\mathbf D\mathbf eu)_\ell=(1\otimes X(\ell))u$.
The inverse of $M$ is
\[
 M^{-1}=\begin{pmatrix}(I-BC)^{-1}&-(I-BC)^{-1}\mathsf b\\-(I-CB)^{-1}\mathsf c&(I-CB)^{-1}\end{pmatrix}.
\]
Apply the first row of $M^{-1}$ to the pair $\bigl((1\otimes X(s))u,(1\otimes X(s)^{-1})u\bigr)$.
Since $\mathsf b(1\otimes X(s)^{-1})=W_{s^{-1}}\otimes1$, we get $(T^{-1}\mathbf D\mathbf eu)_s=\bigl((I-\omega_s)^{-1}\otimes1\bigr)\bigl(1\otimes X(s)-W_{s^{-1}}\otimes1\bigr)u$.
The second row, using $\mathsf c(1\otimes X(s))=W_s\otimes1$ and $CB=\omega_{s^{-1}}\otimes1$, gives the same formula with $s$ replaced by $s^{-1}$.
So, for all $\ell\in\Lt$,
\[
 (T^{-1}\mathbf D\mathbf eu)_\ell=\bigl((I-\omega_\ell)^{-1}\otimes1\bigr)\bigl(1\otimes X(\ell)-W_{\ell^{-1}}\otimes1\bigr)u.
\]
Apply $\mathbf R$ and put $\Lambda_\ell\coloneqq W_\ell(I-\omega_\ell)^{-1}$:
\begin{equation}\label{eq:Sformula}
 S=\Bigl(I+\sum_{\ell\in\Lt}\Lambda_\ell W_{\ell^{-1}}\Bigr)\otimes1-\sum_{\ell\in\Lt}\Lambda_\ell\otimes X(\ell).
\end{equation}
On the other hand $(z-P(X))(G_{ee}\otimes1)=(z-P_0)G_{ee}\otimes1-\sum_\ell P_\ell G_{ee}\otimes X(\ell)$.
So $S=(z-P(X))(G_{ee}\otimes1)$ follows from the two identities
\begin{equation}\label{eq:cavity}
 \text{(i)}\ \ \Lambda_\ell=P_\ell G_{ee}\ \ (\ell\in\Lt),\qquad
 \text{(ii)}\ \ I+\sum_{\ell\in\Lt}\Lambda_\ell W_{\ell^{-1}}=(z-P_0)G_{ee},
\end{equation}
which involve only the free operator $H\coloneqq P(\lambda)$ on the tree.

\emph{Step 5: the cavity identities \eqref{eq:cavity}.}
Recall that $(Hv)(x)=P_0v(x)+\sum_kP_kv(k^{-1}x)$ for all $v\in\C^D\otimes\ell^2(F_d)$ and $x\in F_d$, so the block of $H$ from $y$ to $x$ is $P_k$ if $x=ky$.
In particular the blocks of $H$ between $e$ and its neighbors are $H_{e,\ell^{-1}}=P_\ell$ and $H_{\ell^{-1},e}=P_\ell^*=P_{\ell^{-1}}$.
Removing $e$ from the Cayley tree leaves $2d$ branches; let $\mathrm{Br}_\ell$ be the one containing the neighbor $\ell^{-1}$, that is, the set of $w\ne e$ whose reduced word ends with $\ell^{-1}$.
Let $H_\ell$ be the compression of $H$ to $\C^D\otimes\ell^2(\mathrm{Br}_\ell)$; $\norm{H_\ell}\le K<\abs z$.
Let $\mathcal G_\ell$ be the block at $(\ell^{-1},\ell^{-1})$ of $(z-H_\ell)^{-1}$.
We use the block inversion formula for a $2\times2$ block operator whose lower right block is invertible: the upper left block of the inverse is the inverse of the Schur complement, and the upper right block of the inverse is the upper left block times $-bd^{-1}$.

(a) Take the splitting $\ell^2(F_d)=\ell^2(\{e\})\oplus\ell^2(F_d\setminus\{e\})$.
The lower right block of $z-H$ is $\bigoplus_\ell(z-H_\ell)$, and the coupling to $e$ goes through $P_\ell$ and $P_\ell^*$ at the vertices $\ell^{-1}$.
So
\[
 G_{ee}^{-1}=z-P_0-\sum_{\ell}P_\ell\,\mathcal G_\ell\,P_\ell^*,
\]
and for $w\in\mathrm{Br}_\ell$ the block $G_{e,w}$ equals $G_{ee}P_\ell[(z-H_\ell)^{-1}]_{\ell^{-1},w}$.
Taking $w=\ell^{-1}$ gives $G_{e,\ell^{-1}}=G_{ee}P_\ell\mathcal G_\ell$, that is, $W_\ell=P_\ell\mathcal G_\ell$.

(b) Apply the same Schur complement inside $\mathrm{Br}_\ell$, with root $\ell^{-1}$.
Its neighbors other than $e$ are the vertices $k\ell^{-1}$ with $k\ne\ell$, with coupling blocks $P_k$ (from the root) and $P_k^*$ (back to the root).
Right multiplication by $\ell^{-1}$ is an automorphism of the Cayley tree that commutes with $H$ and maps $\mathrm{Br}_{k^{-1}}$ onto the part of the tree beyond $k\ell^{-1}$; so the diagonal block of the resolvent at $k\ell^{-1}$ in that part is $\mathcal G_{k^{-1}}$.
Hence $\mathcal G_\ell^{-1}=z-P_0-\sum_{k\ne\ell}P_k^*\mathcal G_{k^{-1}}P_k$.
Substituting $j=k^{-1}$ and using $P_{j^{-1}}=P_j^*$,
\[
 \mathcal G_\ell^{-1}=z-P_0-\sum_{j\ne\ell^{-1}}P_j\,\mathcal G_j\,P_j^*=G_{ee}^{-1}+P_\ell^*\mathcal G_{\ell^{-1}}P_\ell,
\]
where the last equality adds back the term $j=\ell^{-1}$ and compares with (a).

(c) Proof of (i).
By (a), $W_{\ell^{-1}}W_\ell=P_\ell^*\mathcal G_{\ell^{-1}}P_\ell\,\mathcal G_\ell$.
So (b) gives $G_{ee}^{-1}=\mathcal G_\ell^{-1}-P_\ell^*\mathcal G_{\ell^{-1}}P_\ell=(I-\omega_\ell)\mathcal G_\ell^{-1}$, hence $G_{ee}=\mathcal G_\ell(I-\omega_\ell)^{-1}$.
Therefore $P_\ell G_{ee}=P_\ell\mathcal G_\ell(I-\omega_\ell)^{-1}=W_\ell(I-\omega_\ell)^{-1}=\Lambda_\ell$.

(d) Proof of (ii).
The $(e,e)$ block of $(z-H)G=1$ reads $(z-P_0)G_{ee}-\sum_kP_kG_{k^{-1},e}=I$.
Since $H$ commutes with right translations, $G_{k^{-1},e}=G_{e,k}$, and by definition of $W_{k^{-1}}$ we have $G_{e,k}=G_{ee}W_{k^{-1}}$.
Thus $(z-P_0)G_{ee}=I+\sum_kP_kG_{ee}W_{k^{-1}}=I+\sum_k\Lambda_kW_{k^{-1}}$, by (i).

\emph{Step 6: conclusion.}
By Steps 3 and 4 and \eqref{eq:cavity}, $S=(z-P(X))(G_{ee}\otimes1_n)$, so
\begin{align*}
 \det(I-B_z(X))&=\det T\cdot\det S\\
 &=\prod_i\det(I-W_{s_i^{-1}}W_{s_i})^n\cdot\det(z-P(X))\det(G_{ee})^n\\
 &=\det(z-P(X))\,\Delta(z)^n.
\end{align*}
\end{proof}

\begin{remark}\label{rem:BClemma11}
In the notation of \cite{BC}, the coefficients $a_i$, the weights $\hat a_i(\mu)$, and the involution $i\mapsto i^*$ correspond to our $P_\ell$, $W_\ell(z)$, and $\ell\mapsto\ell^{-1}$.
Then (a) and the identity $G_{ee}^{-1}=z-P_0-\sum_\ell W_\ell P_{\ell^{-1}}$ (which follows from (a) and $W_\ell=P_\ell\mathcal G_\ell$) are the first formula of \cite[Lemma~11]{BC}, and (i) is its second formula $a_iG_{oo}=\hat a_i(1-\hat a_{i^*}\hat a_i)^{-1}$.
Identity \eqref{eq:Sformula} together with \eqref{eq:cavity} says that $S=(z-P(X))(G_{ee}\otimes1)$ is the Schur complement of $I-B_z(X)$ with respect to $T$; this is what the proof of \cite[Proposition~10]{BC} establishes as $A_1=(A-\mu)(G_{oo}\otimes1)$, up to the sign convention $A-\mu$ versus $\mu-A$.
\end{remark}

\subsection{The population operator}

Let $\ell^2(\pi)$ be as in Section~\ref{sec:transition}.
For $z\in\Omega_*$, define $L_z$ on $\C^D\otimes\ell^2(\pi)\otimes\C^\Lt$ by
\[
 (L_zu)_\ell\coloneqq\sum_{\ell'\ne\ell^{-1}}\bigl(W_{\ell'}(z)\otimes\Pi_\ell^*\bigr)u_{\ell'}\qquad\text{for all }\ell\in\Lt.
\]
The same expansion as for \eqref{eq:traceB} gives 
\begin{equation}\label{eq:traceL}
 \Tr L_z^t=\sum_{\alpha\in\cyc_t}\Tr(W_\alpha(z))\,c(\alpha)
\end{equation}
by \eqref{eq:cz}.
Each $\Pi_\ell^*$ preserves the constants and their orthogonal complement $\ell^2_0(\pi)$, so $L_z=L_z^{\rm triv}\oplus L_z^0$, where $L_z^{\rm triv}$ and $L_z^0$ act on the constants and on $\ell^2_0(\pi)$ respectively.
Since $\Pi_\ell^*\one=\one$, $L_z^{\rm triv}=B_z(\text{trivial representation on }\C)$.
For $\abs z>z_0$ we have $\norm{B_z(X)}\le1/2$ and $\norm{L_z}\le1/2$, because $\Pi^*_\ell$ is a contraction.

\begin{remark}[The adjacency polynomial]
For $P=\sum_\ell\ell$ (so $D=1$), $G(e,x)=G(e,e)\,y(1/z)^{\abs x}$ on the tree, with $y$ from \eqref{eq:y}.
So $W_\ell(z)=y(1/z)$ for all $\ell$ and $L_z=y(1/z)\,\NB$.
Thus $I-L_z$ is singular exactly when $z=\zeta+r/\zeta$ for an eigenvalue $\zeta$ of $\NB$, which is the origin of the atoms in Theorem~\ref{thm:adjsupport}.
\end{remark}

\begin{lemma}[Markov compression]\label{lem:markovcomp}
Let $J\colon\ell^2(\pi)\to L^2(\mu)$ be given by $(Ju)(\xi)=u(\xi(e))$ for all $u\in\ell^2(\pi)$ and $\xi\in\A^{F_d}$; it is an isometry.
For every reduced word $\ell_1\cdots\ell_m$, $J^*\kappa(\ell_1)\cdots\kappa(\ell_m)J=\Pi_{\ell_1}^*\cdots\Pi_{\ell_m}^*$.
\end{lemma}

\begin{proof}
With $g=\ell_1\cdots\ell_m$ we have $(\kappa(g)Ju)(\xi)=u(\xi(g^{-1}))$, and $J^*$ is conditional expectation given $\xi(e)$.
The vertices $x_k=\ell_k^{-1}\cdots\ell_1^{-1}$, $0\le k\le m$, form a self-avoiding path from $e$ to $g^{-1}$, because the word is reduced, and $x_k=\ell_k^{-1}x_{k-1}$.
The labels along it form a Markov chain with transition matrices $\Pi_{\ell_k^{-1}}=\Pi_{\ell_k}^*$.
So $\E[u(\xi(g^{-1}))\mid\xi(e)=a]=(\Pi_{\ell_1}^*\cdots\Pi_{\ell_m}^*u)(a)$.
\end{proof}

\begin{lemma}[Invertibility of the population operator]\label{lem:population}
For $z\in\Omega\coloneqq\C\setminus[-R,R]$, $I-L_z^0$ is invertible.
\end{lemma}

\begin{proof}
The operator $J$ maps mean-zero functions to mean-zero functions, so it induces an isometry $J_0$ from $\C^D\otimes\ell^2_0(\pi)\otimes\C^\Lt$ into $\C^D\otimes L^2_0(\mu)\otimes\C^\Lt$.
Expanding $B_z(\kappa^0)^m$ as in Section~\ref{sec:operators2} and using Lemma~\ref{lem:markovcomp} for the reduced words $i_0\cdots i_{m-1}$, we get $J_0^*B_z(\kappa^0)^mJ_0=(L_z^0)^m$ for all $m\ge0$.
Let $z\in\Omega$.
Then $z\in\Omega_*$, and $z\notin\spec P(\kappa^0)$ because $P(\kappa^0)$ is self-adjoint of norm at most $R$.
By (F1), $I-B_z(\kappa^0)$ is invertible, so $Y(z)\coloneqq J_0^*(I-B_z(\kappa^0))^{-1}J_0$ is holomorphic on $\Omega$.
For $\abs z>z_0$, the Neumann series gives $Y(z)=\sum_m(L_z^0)^m=(I-L_z^0)^{-1}$.
Hence $(I-L_z^0)Y(z)=I$ for large $\abs z$, and by the identity theorem on the connected set $\Omega$ for all $z\in\Omega$.
Since the matrices are square and finite, $I-L_z^0$ is invertible.
\end{proof}

%==============================================================
\section{The cycle expansion}\label{sec:cycles}
%==============================================================

For $t\ge1$ and $z\in\Omega_*$ put $F_t(z)\coloneqq\lim_{N\to\infty}\E\Tr B_z(S_N)^t$.

\begin{proposition}\label{prop:Ft}
For all $t\ge1$ and $z\in\Omega_*$, $F_t(z)$ exists and
\[
 F_t(z)=\sum_{mk=t}\ \sum_{\beta\in\cyc_m}\Tr\bigl(W_\beta(z)^k\bigr)\,c(\beta).
\]
The terms with $k=1$ sum to $\Tr L_z^t$ by \eqref{eq:traceL}.
\end{proposition}

\begin{proof}
By \eqref{eq:traceB} with $X=S_N$, $\E\Tr B_z(S_N)^t=\sum_{\alpha\in\cyc_t}\Tr(W_\alpha)\,\E|\Fix(\alpha,\sigma)|$, a finite sum.
By Proposition~\ref{prop:cycles}, the limit is $\sum_\alpha\Tr(W_\alpha)\sum_{j\mid k(\alpha)}c(u^j)$, where $\alpha=u^{k(\alpha)}$.
By Lemma~\ref{lem:divisors}, this equals $\sum_{mk=t}\sum_{\beta\in\cyc_m}\Tr(W_{\beta^k})c(\beta)$, and $W_{\beta^k}=W_\beta^k$.
\end{proof}

Define the \emph{repeated-cycle series}
\begin{equation}\label{eq:Hser}
 \mathcal H(z)\coloneqq\sum_{m\ge1}\sum_{k\ge2}\frac1{mk}\sum_{\beta\in\cyc_m}\Tr\bigl(W_\beta(z)^k\bigr)\,c(\beta).
\end{equation}
For $\abs z>z_0$ it converges absolutely, since $\abs{\Tr W_\beta^k}\le D(4d)^{-mk}$, $\abs{\cyc_m}\le(2d)^m$, and $c(\beta)\le\abs\A$.
For such $z$ we also set $\log\det(I-L_z)\coloneqq-\sum_{t\ge1}\Tr(L_z^t)/t$, and then Proposition~\ref{prop:Ft} gives
\begin{equation}\label{eq:cyclelog}
 -\sum_{t\ge1}\frac{F_t(z)}t=\log\det(I-L_z)-\mathcal H(z)\qquad(\abs z>z_0).
\end{equation}
Indeed the term $1/t=1/(mk)$ appears once for each factorization $t=mk$, and each cyclic sequence $\beta$ in $\cyc_m$ is counted with its starting letter, even if $\beta$ is a proper power.

%==============================================================
\section{Convergence of the repeated-cycle series}\label{sec:repeated}
%==============================================================

\begin{lemma}\label{lem:analyticH}
The series \eqref{eq:Hser} converges absolutely and uniformly on every compact subset of $\Omega_*$.
So $\mathcal H$ is holomorphic on $\Omega_*$.
\end{lemma}

\begin{proof}
Let $\mathcal K\subset\Omega_*$ be compact.
\emph{Powers of $B_z(\lambda)$.}
By (F2) and upper semicontinuity of the spectral radius, $s\coloneqq\sup_{z\in\mathcal K}\rad B_z(\lambda)<1$.
Fix $s_1\in(s,1)$.
For each $z_1\in\mathcal K$ there is $n(z_1)$ with $\norm{B_{z_1}(\lambda)^{n(z_1)}}<s_1^{n(z_1)}$, and by continuity this holds near $z_1$.
Cover $\mathcal K$ by finitely many such neighborhoods, with exponents $n_1,\dots,n_p$.
Writing $n=an_j+b$ with $0\le b<n_j$ shows that there is $C_1$ with $\norm{B_z(\lambda)^n}\le C_1s_1^n$ for all $n\ge0$ and $z\in\mathcal K$.

\emph{Hilbert--Schmidt bound.}
For $\alpha=\ell_1\cdots\ell_m\in\cyc_m$ let $W'_\alpha\coloneqq W_{\ell_2}\cdots W_{\ell_m}W_{\ell_1}$; then $\Tr((W'_\alpha)^k)=\Tr(W_\alpha^k)$ and $\rad W'_\alpha=\rad W_\alpha$, because $W_\alpha$ and $W'_\alpha$ are the products $YX$ and $XY$ for $X=W_{\ell_2}\cdots W_{\ell_m}$ and $Y=W_{\ell_1}$.
Fix $\mathbf v\in\C^D$ and write
\[
 B_z(\lambda)^m(\mathbf v\otimes\delta_e\otimes e_{\ell_1})=\sum_{g\in F_d}\sum_{\ell\in\Lt}\eta_{g,\ell}\otimes\delta_g\otimes e_\ell,\qquad\eta_{g,\ell}\in\C^D.
\]
By the block formula for $B_z(\lambda)^m$, the component at $\delta_\alpha\otimes e_{\ell_1}$ comes from the unique sequence $(i_0,\dots,i_m)=(\ell_1,\ell_2,\dots,\ell_m,\ell_1)$; it is admissible because $\alpha$ is cyclically reduced, its group element is $\lambda(\ell_1)\cdots\lambda(\ell_m)\delta_e=\delta_\alpha$, and its matrix factor is $W'_\alpha$.
Hence $W'_\alpha\mathbf v=\eta_{\alpha,\ell_1}$ for every $\alpha\in\cyc_m$ with first letter $\ell_1$.
If $\alpha_1\ne\alpha_2$ are two such words, then $\delta_{\alpha_1}\otimes e_{\ell_1}\perp\delta_{\alpha_2}\otimes e_{\ell_1}$.
Let $u=\sum_\alpha u_\alpha+u'$ be a finite sum of pairwise orthogonal vectors; then
$\norm{u}^2=\sum_\alpha\norm{u_\alpha}^2+\norm{u'}^2\ge\sum_\alpha\norm{u_\alpha}^2$.
Apply this to
\[
 u=B_z(\lambda)^m\bigl(\mathbf v\otimes\delta_e\otimes e_{\ell_1}\bigr),\qquad
 u_\alpha=W'_\alpha\mathbf v\otimes\delta_\alpha\otimes e_{\ell_1}\quad(\alpha\in\cyc_m\text{ with first letter }\ell_1),
\]
where $u_\alpha$ is the component of $u$ at $\delta_\alpha\otimes e_{\ell_1}$ and $u'=u-\sum_\alpha u_\alpha$ has no component at these positions.
Since $\delta_\alpha$ and $e_{\ell_1}$ are unit vectors, $\norm{u_\alpha}=\norm{W'_\alpha\mathbf v}$, so
\[
 \sum_\alpha\norm{W'_\alpha\mathbf v}^2\le\norm{u}^2\le\norm{B_z(\lambda)^m}^2\norm{\mathbf v}^2\le C_1^2s_1^{2m}\norm{\mathbf v}^2,
\]
where the sum is over all $\alpha\in\cyc_m$ with first letter $\ell_1$.
Apply this to each vector of an orthonormal basis $\mathbf v_1,\dots,\mathbf v_D$ of $\C^D$ and add; since $\norm{T}_{\rm HS}^2=\sum_j\norm{T\mathbf v_j}^2$, we get $\sum_\alpha\norm{W'_\alpha}_{\rm HS}^2\le D\,C_1^2s_1^{2m}$ for each $\ell_1$.
Summing over the $2d$ letters $\ell_1$,
\begin{equation}\label{eq:HS}
 \sum_{\alpha\in\cyc_m}\norm{W'_\alpha}_{\rm HS}^2\le 2d\,D\,C_1^2s_1^{2m}.
\end{equation}
\emph{Spectral radius and traces.}
The matrix $(W'_\alpha)^k$ is the block of $B_z(\lambda)^{mk}$ along $\alpha^k$, so $\norm{(W'_\alpha)^k}\le\norm{B_z(\lambda)^{mk}}$ and, by Gelfand's formula, $\rad W'_\alpha\le(\rad B_z(\lambda))^m\le s^m$.
For every complex square matrix $T$ and $k\ge2$, $\abs{\Tr T^k}\le\rad(T)^{k-2}\norm T_{\rm HS}^2$: indeed $\Tr T^k$ is the sum of the $k$th powers of the eigenvalues, and by Schur triangularization the squared moduli of the eigenvalues sum to at most $\norm T^2_{\rm HS}$.

\emph{Conclusion.}
By these bounds and $c(\beta)\le\abs\A$, the absolute value of the double series is at most
\[
 \abs\A\,2dD\,C_1^2\sum_{m\ge1}\frac{s_1^{2m}}m\sum_{k\ge2}\frac{s^{m(k-2)}}k\le\frac{\abs\A\,dD\,C_1^2}{1-s}\sum_{m\ge1}\frac{s_1^{2m}}m<\infty,
\]
uniformly on $\mathcal K$.
Each term is holomorphic, so the lemma follows.
\end{proof}

%==============================================================
\section{The first-order Cauchy transform and its support}\label{sec:cauchy}
%==============================================================

For a compactly supported distribution $\eta$ and $z\in\C\setminus\supp\eta$, let
$\Cau_\eta(z)\coloneqq\eta\bigl(x\mapsto \chi(x)\,(z-x)^{-1}\bigr)$, where $\chi\in C_c^\infty(\R)$
equals $1$ on a neighborhood of $\supp\eta$ and vanishes on a neighborhood of $z$
(if $z\in\R$).
The value does not depend on $\chi$: two such cutoffs differ by a function that
vanishes on a neighborhood of $\supp\eta$, and $\eta$ vanishes on such functions.
For $\abs z>K$, $\Cau_\eta(z)=\sum_{n\ge0}\eta(x\mapsto x^n)z^{-n-1}$.
For $\eta=\nu_0$, $\Cau_{\nu_0}(z)=(\tr_D\otimes\tau)(z-P(\lambda))^{-1}=\tr_DG_{ee}(z)$.
For a matrix function $M(z)$ with $M(z)$ invertible, we define $\partial_z\log\det M\coloneqq\Tr(M^{-1}M')$; by Jacobi's formula for the derivative of a determinant, this equals $(\det M)'/\det M$.

\begin{proposition}\label{prop:keyidentity}
For all $z\in\C$ with $\abs z>z_0$,
\[
 D\,\Cau_{\nu_1^\circ}(z)=\partial_z\log\det(I-L_z^0)-\mathcal H'(z)-D\,\Cau_{\nu_0}(z).
\]
\end{proposition}

\begin{proof}
\emph{Step 1: comparing powers of $N$.}
Fix $\abs z>z_0$.
By Lemma~\ref{lem:IB} with $X=S_N$, taking logarithmic derivatives,
\begin{equation}\label{eq:logder}
 \partial_z\log\det(I-B_z(S_N))=\Tr(z-P(S_N))^{-1}+N\,\frac{\Delta'(z)}{\Delta(z)}.
\end{equation}
We take expectations and compare Laurent coefficients at infinity.
In arguments of $\nu_j$, $x^n$ denotes the function $x\mapsto x^n$, and $n\ge0$ is fixed.

\emph{The left side.}
The coefficient of $z^{-n-1}$ in $\E\,\partial_z\log\det(I-B_z(S_N))$ is a finite linear
combination, with coefficients independent of $N$, of the numbers $\E|\Fix(\alpha,\sigma)|$
with $\alpha\in\cyc_t$ and $t\le n$.
Indeed, $\partial_z\log\det(I-B_z)=-\sum_{t\ge1}t^{-1}\partial_z\Tr B_z^t$ with uniform
convergence for $\abs z>z_0$, and by \eqref{eq:traceB},
$\E\Tr B_z(S_N)^t=\sum_{\alpha\in\cyc_t}\Tr(W_\alpha(z))\,\E|\Fix(\alpha,\sigma)|$.
By Lemma~\ref{lem:weights}(b), each $W_\ell(z)$ is a power series in $1/z$ without
constant term, so $\Tr W_\alpha(z)$ has a Laurent expansion starting at $z^{-t}$ and
$\partial_z\Tr W_\alpha(z)=O(z^{-t-1})$.
Thus only $t\le n$ contributes to the coefficient of $z^{-n-1}$.
By Theorems~\ref{thm:rational} and~\ref{thm:firstorder}, $\E|\Fix(\alpha,\sigma)|=\fix(\alpha)+O(1/N)$,
where the implied constant depends on $\alpha$.
Hence
\[
 [z^{-n-1}]\ \E\,\partial_z\log\det(I-B_z(S_N))=a_n+O_n(1/N),
\]
where $a_n$ is the coefficient of $z^{-n-1}$ in $\partial_z\bigl(-\sum_{t\ge1}F_t/t\bigr)$.

\emph{The right side.}
For $\abs z>K$ we have $\Tr(z-P(S_N))^{-1}=\sum_{n\ge0}\Tr P(S_N)^n\,z^{-n-1}$, and by
Theorem~\ref{thm:master} with $m=2$ and $h(x)=x^n$,
\[
 \E\Tr P(S_N)^n=DN\,\nu_0(x^n)+D\,\nu_1(x^n)+O_n(1/N).
\]
Let $c_n$ be the coefficient of $z^{-n-1}$ in $\Delta'/\Delta$; it does not depend on $N$.

\emph{Comparison.}
Taking expectations in \eqref{eq:logder} and extracting the coefficient of $z^{-n-1}$ gives,
for all large admissible $N$,
\[
 a_n+O_n(1/N)=N\bigl(D\,\nu_0(x^n)+c_n\bigr)+D\,\nu_1(x^n)+O_n(1/N).
\]
Dividing by $N$ and letting $N\to\infty$ gives $c_n=-D\,\nu_0(x^n)$.
Inserting this and letting $N\to\infty$ gives $a_n=D\,\nu_1(x^n)$.
Since $\Cau_{\nu_j}(z)=\sum_{n\ge0}\nu_j(x^n)z^{-n-1}$ for $\abs z>K$, we obtain
\[
 \frac{\Delta'}{\Delta}=-D\,\Cau_{\nu_0},\qquad
 D\,\Cau_{\nu_1}=\partial_z\Bigl(-\sum_{t\ge1}\frac{F_t}{t}\Bigr)=\partial_z\log\det(I-L_z)-\mathcal H'(z),
\]
the last equality by \eqref{eq:cyclelog}.

\emph{Step 2: removing the constants.}
Apply Lemma~\ref{lem:IB} to the trivial representation on $\C$, for which $B_z$ equals $L_z^{\rm triv}$: $\det(I-L_z^{\rm triv})=\det(z-P_{\rm triv})\,\Delta(z)$.
Hence $\partial_z\log\det(I-L_z^{\rm triv})=\Tr(z-P_{\rm triv})^{-1}-D\Cau_{\nu_0}(z)$.
Since $L_z=L_z^{\rm triv}\oplus L_z^0$, subtracting gives
\[
 \partial_z\log\det(I-L_z^0)=D\Cau_{\nu_1}+\mathcal H'-\Tr(z-P_{\rm triv})^{-1}+D\Cau_{\nu_0}.
\]
Finally $D\Cau_{\nu_1^\circ}=D\Cau_{\nu_1}-\Tr(z-P_{\rm triv})^{-1}$ by the definition of $\nu_1^\circ$.
\end{proof}

\begin{lemma}\label{lem:inversion}
Let $\eta$ be a compactly supported distribution, $J\subset\R$ an open interval, and suppose there is a holomorphic function $F$ on $\C\setminus(\R\setminus J)$ with $F=\Cau_\eta$ on $\C\setminus\R$.
Then $J\cap\supp\eta=\varnothing$.
\end{lemma}

\begin{proof}
Let $h\in C_c^\infty(J)$ and $p_\eps(x)=\eps/(\pi(x^2+\eps^2))$.
Then $\frac1{2\pi i}\int h(x)\bigl(\Cau_\eta(x-i\eps)-\Cau_\eta(x+i\eps)\bigr)dx=\eta(h*p_\eps)$, and $h*p_\eps\to h$ in $C^k$ on compact sets for every $k$, so this tends to $\eta(h)$ as $\eps\downarrow0$.
On the other hand, $\Cau_\eta(x\mp i\eps)=F(x\mp i\eps)\to F(x)$ uniformly on $\supp h$, so the left side tends to $0$.
Thus $\eta(h)=0$ for all $h\in C_c^\infty(J)$.
\end{proof}

\begin{proof}[Proof of Proposition~\ref{prop:support}]
By Lemma~\ref{lem:population}, $z\mapsto\partial_z\log\det(I-L_z^0)=\Tr[(I-L_z^0)^{-1}(-\partial_zL_z^0)]$ is holomorphic on $\Omega=\C\setminus[-R,R]$.
By Lemma~\ref{lem:analyticH}, $\mathcal H'$ is holomorphic on $\Omega_*\supset\Omega$, and by Lemma~\ref{lem:weights} so is $\Cau_{\nu_0}=\tr_DG_{ee}$.
Let $F$ be the right side of Proposition~\ref{prop:keyidentity}, extended to $\Omega$.
The function $\Cau_{\nu_1^\circ}$ is holomorphic on the half planes $\{\pm\operatorname{Im}z>0\}$ and agrees with $F/D$ for large $\abs z$.
Each half plane is connected, so $\Cau_{\nu_1^\circ}=F/D$ on both.
For every open interval $J$ disjoint from $[-R,R]$, $F/D$ is holomorphic on $\C\setminus(\R\setminus J)\subset\Omega$.
Lemma~\ref{lem:inversion} gives $J\cap\supp\nu_1^\circ=\varnothing$.
Since $J$ is arbitrary, $\supp\nu_1^\circ\subset[-R,R]$.
\end{proof}

\begin{remark}[Why the constants are removed]
The full operator $I-L_z$ can be singular outside $[-R,R]$, because $L_z^{\rm triv}$ reflects the constant vector.
We cancel its determinant before continuing, so only $I-L_z^0$ has to be invertible there.
For a scalar constant polynomial $P=P_0$ all weights and $\mathcal H$ vanish, and the identity gives $\Cau_{\nu_1^\circ}(z)=-(z-P_0)^{-1}$, the effect of deleting one constant vector.
No invertibility of the coefficients $P_\ell$ is used.
\end{remark}

%==============================================================
\section{Completion of the proof}\label{sec:completion}
%==============================================================

\subsection{From linear to arbitrary polynomials}

\begin{lemma}[Linearization {\cite[proof of Theorem~2.19]{vH}}]\label{lem:linearization}
Let $P\in M_D(\C)\otimes\C[F_d]$.
There are a self-adjoint linear polynomial $Q$ with matrix coefficients of some size, a number $t_*\ge0$, and a continuous strictly increasing function $\varphi\colon[t_*,\infty)\to\R$, such that for every unitary representation $X$ of $F_d$, $\norm{Q(X)}\ge t_*$ and $\norm{P(X)}=\varphi(\norm{Q(X)})$.
\end{lemma}

\begin{proof}
This is Pisier's linearization trick in the form of Lehner \cite{Pis,Leh}.
Write $P(X)=\sum_{i,j}A_{ij}\otimes Y_i^*Y_j$, where $q_0$ is the degree of $P$ and $Y_1,\dots,Y_n$ are the unitaries $X(g)$ with $\abs g\le\lceil q_0/2\rceil$.
The survey \cite[Lemmas~2.20 and~2.21]{vH} gives matrices $A'_i$ and a constant $C_0\ge0$ with $\norm{P(X)}=\norm{\sum_iA'_i\otimes Y_i}^2-C_0$ for all $X$; here $\sum_iA'_i\otimes Y_i$ is a polynomial of about half the degree.
Iterating until the degree is one, and replacing a final non-self-adjoint linear polynomial by its self-adjoint dilation, which has the same norm, gives $\norm{P(X)}=\varphi_1\circ\cdots\circ\varphi_s(\norm{Q(X)})$ with $\varphi_k(t)=t^2-C_k$.
Each intermediate quantity is a norm and so is nonnegative; let $t_*$ be the smallest $t\ge0$ for which all intermediate quantities are nonnegative.
On $[t_*,\infty)$ each $\varphi_k$ is continuous and strictly increasing, and $\norm{Q(X)}\ge t_*$ for all $X$.
\end{proof}

\begin{proposition}[Upper bound]\label{prop:upper}
For every $P\in M_D(\C)\otimes\C[F_d]$ and $\eps>0$, $\Prob\bigl(\norm{P(U_N)}\ge\norm{P(\lambda\oplus\kappa^0)}+\eps\bigr)=O(1/N)$.
\end{proposition}

\begin{proof}
Take $Q$, $t_*$, $\varphi$ from Lemma~\ref{lem:linearization}, and let $\rho\coloneqq\norm{Q(\lambda\oplus\kappa^0)}\ge t_*$.
Then $\norm{P(\lambda\oplus\kappa^0)}=\varphi(\rho)$.
Choose $\delta>0$ with $\varphi(\rho+\delta)=\varphi(\rho)+\eps$.
If $\norm{Q(U_N)}<\rho+\delta$, then $\norm{P(U_N)}=\varphi(\norm{Q(U_N)})<\varphi(\rho)+\eps$.
So the probability in question is at most $\Prob(\norm{Q(U_N)}\ge\rho+\delta)$, which is $O(1/N)$ by Theorem~\ref{thm:linear} applied to $Q$, where $R=\rho$.
\end{proof}

\begin{proposition}[Dependence on $\eps$ for general $P$]\label{prop:rate}
For every $P\in M_D(\C)\otimes\C[F_d]$ there is a constant $C_P$, depending also on $d$, $\A$, $\pi$, $(\pi_i)$, and $N_0$, such that for all $\eps>0$ and all admissible $N$,
\[
 \Prob\bigl(\norm{P(U_N)}\ge\norm{P(\lambda\oplus\kappa^0)}+\eps\bigr)\le C_P\,\eps^{-9}N^{-1}.
\]
Consequently, for every $\omega_N\to\infty$, $\Prob\bigl(\norm{P(U_N)}\ge\norm{P(\lambda\oplus\kappa^0)}+\omega_NN^{-1/9}\bigr)\to0$; that is, $\norm{P(U_N)}\le\norm{P(\lambda\oplus\kappa^0)}+O_{\mathbb P}(N^{-1/9})$.
\end{proposition}

\begin{proof}
Take $Q$, $t_*$, $\varphi=\varphi_1\circ\cdots\circ\varphi_s$ as in Lemma~\ref{lem:linearization}, let $K_Q=\norm Q_{\max}$, and let $\rho=\norm{Q(\lambda\oplus\kappa^0)}$.
On $[t_*,K_Q]$ we have $\varphi'=\prod_k2t_k$, where $t_k$ is the value at $t$ of the composition of the functions $\varphi_{k+1},\dots,\varphi_s$; these are increasing, so $t_k\le K_k$, the maximal norm of the corresponding intermediate polynomial.
Thus $\varphi'\le L_P\coloneqq\prod_k2K_k$.
If $\varphi(\rho)+\eps>\varphi(K_Q)$, the probability in question is zero, because $\norm{P(U_N)}\le\varphi(K_Q)$.
Otherwise the number $\delta$ with $\varphi(\rho+\delta)=\varphi(\rho)+\eps$ satisfies $\delta\ge\eps/L_P$, and as in the proof of Proposition~\ref{prop:upper} the probability is at most $\Prob(\norm{Q(U_N)}\ge\rho+\eps/L_P)$.
Apply Theorem~\ref{thm:linearquant} to $Q$ (here $R=\rho$), whose matrix size $D'$ and constant $K_Q$ depend only on $P$.
For the last assertion, take $\eps=\omega_NN^{-1/9}$.
\end{proof}

\begin{remark}\label{rem:rate}
\begin{enumerate}
\item The exponent $9$ is that of $\norm{\hat h^{(9)}}_{L^2}$.
Since $\hat h^{(9)}$ is supported where $K\abs{\cos\theta}$ lies in the transition window of $h$, which has $\theta$-measure of order $\eps$ when $R<K$, one expects $\norm{\hat h^{(9)}}_{L^2}\approx\eps^{-17/2}$, with a constant depending on $K-R$, and hence a rate $N^{-2/17}$.
A numerical computation of $\norm{\hat h^{(9)}}_{L^2}$ for a smoothstep profile gave the exponent $8.50$ for $R=0.5$, $K=1$; we have not proved it.
\item The corresponding tail bounds in~\cite[Theorems~3.4 and~3.9]{CGTV} are of the form $N^{-1}(\eps^{-1}\log(1/\eps))^8$.
We expect the same here, by applying Theorem~\ref{thm:master} to polynomial approximations of the cutoff $h$ of degree $\eps^{-1}$ times a power of $\log(1/\eps)$, and bounding $\nu_1^\circ$ of the approximation error by Theorem~\ref{thm:smooth}; we have not carried this out.
\item Only the support of the first-order coefficient is known, so order $m=2$ is the highest order used.
A better power of $N$ would follow from the supports of $\nu_j$, $2\le j<m$, being contained in $[-R,R]$ as well.
\item Only the upper bound has a rate here.
The lower bounds of Section~\ref{sec:lower} are qualitative, and their rate depends on how much of the spectral measure of $P(\lambda\oplus\kappa^0)$ lies near its norm.
\end{enumerate}
\end{remark}

\subsection{The lower bound}\label{sec:lower}

For a vertex $v$ recall $\xi_v(g)=\chi(\sigma(g)v)$.
A \emph{cylinder function} is a function on $\A^{F_d}$ that depends on finitely many coordinates.

\begin{lemma}[Empirical averages]\label{lem:empirical}
For every bounded cylinder function $f$ (scalar or vector valued), $\frac1N\sum_{v\in[N]}f(\xi_v)\to\E_\mu f$ in probability.
\end{lemma}

\begin{proof}
Say $f$ depends on the labels in the ball of radius $n$, with $\abs f\le1$.
By Lemma~\ref{lem:local}(a), $\E\frac1N\sum_vf(\xi_v)=\E_\mu f+O_n(1/N)$.
By Lemma~\ref{lem:local}(b), applied to the pairs $v\ne v'$, the second moment is $(\E_\mu f)^2+O_n(1/N)$, the diagonal terms $v=v'$ contributing $O(1/N)$.
So the variance is $O_n(1/N)$.
\end{proof}

\begin{proposition}\label{prop:lowerkappa}
For every $P$ and $\eps>0$, $\Prob(\norm{P(U_N)}\ge\norm{P(\kappa^0)}-\eps)\to1$.
\end{proposition}

\begin{proof}
Let $(\chi,\sigma)$ be a random pair as in the definition of the DRBM (Section~\ref{sec:measure}).
For a vertex $v\in[N]$ define the labeling of the Cayley tree seen from $v$ by
\[
 \xi_v(g)\coloneqq\chi(\sigma(g)v)\qquad(g\in F_d),
\]
as in Section~\ref{sec:explore}; it is an element of $\A^{F_d}$ and depends on $(\chi,\sigma)$.
Let $f\colon\A^{F_d}\to\C^D$ be a cylinder function, that is, one that depends only on finitely many coordinates.
Then $F_f\in\C^D\otimes\C^N$, defined by $F_f(v)=f(\xi_v)$ for $v\in[N]$, is a random vector, and it also depends on $(\chi,\sigma)$.
Recall that $(\kappa(g)f)(\xi)=f(\xi_{g^{-1}})$, where for a labeling $\xi$ the labeling $\xi_g$ is defined by $\xi_g(h)=\xi(hg)$.
Since $\xi_{\sigma(g)^{-1}u}(h)=\chi(\sigma(hg^{-1})u)=\xi_u(hg^{-1})$, we have
$(1\otimes S_N(g))F_f=F_{\kappa(g)f}$ for all $g\in F_d$.
Hence $P(S_N)F_f=F_{P(\kappa)f}$.

Let $f$ have $\E_\mu f=0$ and $f\ne0$, and let $m_N\coloneqq\frac1N\sum_vf(\xi_v)$, which tends to $0$ in probability by Lemma~\ref{lem:empirical}.
Then $F^\circ\coloneqq F_f-m_N\otimes\one$ lies in $\C^D\otimes\one^\perp$, $\norm{F^\circ}\le\norm{F_f}$, and $P(U_N)F^\circ=F_{P(\kappa)f}-(P_{\rm triv}m_N)\otimes\one$.
By Lemma~\ref{lem:empirical} applied to $\abs f^2$ and $\abs{P(\kappa)f}^2$, $N^{-1}\norm{F_f}^2\to\norm f^2_{L^2(\mu)}$ and $N^{-1}\norm{F_{P(\kappa)f}}^2\to\norm{P(\kappa)f}^2_{L^2(\mu)}$ in probability.
Therefore $\norm{P(U_N)}\ge\norm{P(U_N)F^\circ}/\norm{F^\circ}\ge\norm{P(\kappa)f}/\norm f-o(1)$ in probability.
Cylinder functions with mean zero are dense in $\C^D\otimes L^2_0(\mu)$, where $P(\kappa)$ acts as $P(\kappa^0)$.
Taking $f$ with $\norm{P(\kappa)f}/\norm f\ge\norm{P(\kappa^0)}-\eps/2$ proves the claim.
\end{proof}

\begin{proposition}\label{prop:lowerlambda}
For every $P$ and $\eps>0$, $\Prob(\norm{P(U_N)}\ge\norm{P(\lambda)}-\eps)\to1$.
\end{proposition}

\begin{proof}
Fix $k\ge1$ and write $(P^*P)^k=\sum_wc_w\otimes w$.
Then $\Tr(P^*P)^k(S_N)=\sum_w\Tr(c_w)\,|\Fix(w,\sigma)|$, a finite sum.
For $w\ne e$, $\E|\Fix(w,\sigma)|=O(1)$ by Theorem~\ref{thm:firstorder}, so $|\Fix(w,\sigma)|/N\to0$ in probability by Markov's inequality.
Also $\Tr$ on $\C^D\otimes\one^\perp$ differs from $\Tr$ on $\C^D\otimes\C^N$ by at most $D\,\norm P_{\max}^{2k}$.
Hence $\frac1{DN}\Tr(P(U_N)^*P(U_N))^k\to(\tr_D\otimes\tau)\bigl((P(\lambda)^*P(\lambda))^k\bigr)\eqqcolon a_k$ in probability.
The left side is at most $\norm{P(U_N)}^{2k}$.
The state $\tr_D\otimes\tau$ is faithful on $M_D(\C)\otimes C^*_{\rm red}(F_d)$: if $x$ lies in this algebra and $(\tr_D\otimes\tau)(x^*x)=0$, then $x(\xi\otimes\delta_e)=0$ for all $\xi\in\C^D$, and since $x$ commutes with right translations of $\ell^2(F_d)$, also $x(\xi\otimes\delta_g)=0$ for all $g\in F_d$, so $x=0$.
Hence the spectral measure of $P(\lambda)^*P(\lambda)$ with respect to this state has $\norm{P(\lambda)}^2$ in its support, and $a_k^{1/2k}\to\norm{P(\lambda)}$ as $k\to\infty$.
Choose $k$ with $a_k^{1/2k}\ge\norm{P(\lambda)}-\eps/2$, and then let $N\to\infty$.
\end{proof}

\subsection{Proof of Theorem~\ref{thm:main}}

By Proposition~\ref{prop:upper}, $\Prob(\norm{P(U_N)}\ge\norm{P(\lambda\oplus\kappa^0)}+\eps)=O(1/N)$.
Since $\norm{P(\lambda\oplus\kappa^0)}=\max\{\norm{P(\lambda)},\norm{P(\kappa^0)}\}$, Propositions~\ref{prop:lowerkappa} and~\ref{prop:lowerlambda} give $\Prob(\norm{P(U_N)}\ge\norm{P(\lambda\oplus\kappa^0)}-\eps)\to1$.
Together these prove convergence in probability and the tail bound.
\qed

%==============================================================
\section{Outliers of the adjacency matrix}\label{sec:outliers}
%==============================================================

In this section $\pi_i=\bar\pi$ for all $i$ with $\bar\pi$ symmetric, and $T$, $t_j$, $k_*$, $\lambda_j$, $\mathrm{Out}_N(\eta)$ are as in Section~\ref{sec:results}.
We prove Theorem~\ref{thm:outliers}.
The expected number of outliers is read off from the first-order coefficient $\nu_1$ (Sections~\ref{sec:expout} and~\ref{sec:extb}).
The lower bound comes from approximate eigenvectors built from the Kesten--Stigum martingale (Sections~\ref{sec:eigenfn} and~\ref{sec:existence}).

\subsection{The exterior eigenvalues of $\NB$}\label{sec:extb}
\begin{lemma}\label{lem:extB}
\begin{enumerate}
\item[(a)] $\NB=M_0\otimes T$, where $(M_0)_{\ell,\ell'}=\ind{\ell'\ne\ell^{-1}}$, and the multiset $\mathcal E$ of eigenvalues $\zeta$ of $\NB$ with $\abs\zeta>\sqrt r$ is $\{rt_j:j\le k_*\}$.
\item[(b)] $\abs{\lambda_j}=r\abs{t_j}+1/\abs{t_j}>2\sqrt r$ for $j\le k_*$, and $\lambda_1=2d$.
\end{enumerate}
\end{lemma}
\begin{proof}
(a) Since $\Pi_\ell=T$ for all $\ell$, \eqref{eq:NB} gives $\NB=M_0\otimes T$.
As in the proof of Proposition~\ref{prop:twoblocks}, $M_0$ is symmetric with eigenvalues $r$ (once), $-1$ ($d-1$ times), and $1$ ($d$ times).
The matrix $T$ is self-adjoint on $\ell^2(\pi)$, because $\pi(a)T(a,c)=\bar\pi(a,c)=\pi(c)T(c,a)$; so it is diagonalizable with real eigenvalues.
Hence the eigenvalues of $\NB$ are the products of an eigenvalue of $M_0$ with an eigenvalue of $T$, with multiplicities: $rt_j$ and $\pm t_j$.
Since $\abs{t_j}\le1<\sqrt r$, only the numbers $rt_j$ can have modulus larger than $\sqrt r$, and $\abs{rt_j}>\sqrt r$ if and only if $\abs{t_j}>r^{-1/2}$.

(b) $t_j$ is real and $\lambda_j=\zeta+r/\zeta$ for $\zeta=rt_j$, so $\abs{\lambda_j}=r\abs{t_j}+1/\abs{t_j}$.
By the arithmetic--geometric mean inequality this is at least $2\sqrt r$, with equality only if $\abs{t_j}=r^{-1/2}$.
\end{proof}

\subsection{The expected number of outliers}\label{sec:expout}
\begin{proposition}\label{prop:expout}
For $\eta>0$ with $2\sqrt r+\eta\notin\{\abs{\lambda_j}:j\le k_*\}$, $\lim_{N\to\infty}\E\,\mathrm{Out}_N(\eta)=k_\eta$.
\end{proposition}
\begin{proof}
Let $h\colon\R\to[0,1]$ be smooth and vanish on a neighborhood of $[-2\sqrt r,2\sqrt r]$.
By Theorem~\ref{thm:smooth} with $m=2$, for the adjacency polynomial ($D=1$), $\E\Tr h(A_N)=N\nu_0(h)+\nu_1(h)+O_h(1/N)$.
Since $\supp\nu_0\subset\spec A_\infty=[-2\sqrt r,2\sqrt r]$, we have $\nu_0(h)=0$.
By Theorem~\ref{thm:adjsupport}, $\nu_1-\sum_{\zeta\in\mathcal E}\delta_{\lambda_\zeta}$ is supported in $[-2\sqrt r,2\sqrt r]$, so $\nu_1(h)=\sum_{\zeta\in\mathcal E}h(\lambda_\zeta)$.
By Lemma~\ref{lem:extB}, $\{\lambda_\zeta:\zeta\in\mathcal E\}=\{\lambda_j:j\le k_*\}$ as multisets.
Hence
\begin{equation}\label{eq:expcount}
 \lim_{N\to\infty}\E\Tr h(A_N)=\sum_{j\le k_*}h(\lambda_j).
\end{equation}
Choose $\delta\in(0,\eta/2)$ such that no $\abs{\lambda_j}$ lies in $[2\sqrt r+\eta-\delta,\,2\sqrt r+\eta+\delta]$, and even smooth functions $h_\pm\colon\R\to[0,1]$ such that $h_+=1$ on $\{\abs x\ge2\sqrt r+\eta\}$ and $h_+=0$ on $\{\abs x\le2\sqrt r+\eta-\delta\}$, and $h_-=1$ on $\{\abs x\ge2\sqrt r+\eta+\delta\}$ and $h_-=0$ on $\{\abs x\le2\sqrt r+\eta\}$.
Both vanish near $[-2\sqrt r,2\sqrt r]$, and $h_-\le\ind{\abs x>2\sqrt r+\eta}\le h_+$, so $\Tr h_-(A_N)\le\mathrm{Out}_N(\eta)\le\Tr h_+(A_N)$.
By \eqref{eq:expcount} and the choice of $\delta$, both bounds have the same limit in expectation, namely $k_\eta$.
\end{proof}

\subsection{Eigenfunctions of the limit operator}\label{sec:eigenfn}
Recall that $\mu$ is the law of the Markov labeling $\xi$ of the Cayley tree (Section~\ref{sec:limit}): $\xi(e)$ has law $\pi$, and along each edge from $x$ to $\ell x$ the label moves from $a$ to $c$ with probability $T(a,c)$.
Let $A=\sum_\ell\kappa(\ell)$ be the adjacency polynomial in the Koopman representation, so $(Af)(\xi)=\sum_\ell f(\xi_{\ell^{-1}})$.
Let $u\colon\A\to\R$ satisfy $Tu=tu$, $\sum_a\pi(a)u(a)=0$, $\sum_a\pi(a)u(a)^2=1$, with $\abs t>r^{-1/2}$, and put
\[
 f_k(\xi)\coloneqq\sum_{\abs x=k}u(\xi(x)),\qquad Y_k\coloneqq(rt)^{-k}f_k\qquad(k\ge1),\qquad\lambda\coloneqq rt+\frac1t,
\]
where $x$ runs over the elements of $F_d$ of word length $k$.
These are cylinder functions.

\begin{lemma}\label{lem:KS}
\begin{enumerate}
\item[(a)] For every labeling $\xi$ and every $k\ge2$, $(Af_k)(\xi)=f_{k+1}(\xi)+rf_{k-1}(\xi)$.
Consequently, for $k\ge2$, $(A-\lambda)Y_k=rt\,(Y_{k+1}-Y_k)+t^{-1}(Y_{k-1}-Y_k)$.
\item[(b)] Under $\mu$, $(Y_k)_{k\ge1}$ is a martingale with respect to the filtration $\mathcal F_k=\sigma(\xi(y):\abs y\le k)$, with mean zero, and
$\E_\mu(Y_{k+1}-Y_k)^2=c\,(rt^2)^{-k}$, where $c=2d(1-t^2)/(rt)^2$.
\item[(c)] $\norm{Y_k}_{L^2(\mu)}^2\ge\norm{Y_1}_{L^2(\mu)}^2=2d(1+rt^2)/(rt)^2>0$ for all $k\ge1$.
\item[(d)] If $u'$ is another function as above, with eigenvalue $t'$, and $\sum_a\pi(a)u(a)u'(a)=0$, then the corresponding functions satisfy $\langle Y_k,Y'_k\rangle_{L^2(\mu)}=0$ for all $k$.
\item[(e)] $\norm{(A-\lambda)Y_K}_{L^2(\mu)}/\norm{Y_K}_{L^2(\mu)}\to0$ as $K\to\infty$.
\end{enumerate}
\end{lemma}
\begin{proof}
(a) We have $(Af_k)(\xi)=\sum_\ell\sum_{\abs x=k}u(\xi(x\ell^{-1}))$.
Each $y=x\ell^{-1}$ has $\abs y=k\pm1$.
A word $y$ with $\abs y=k+1$ arises from exactly one pair $(x,\ell)$ (delete the last letter of $y$), and a word $y$ with $\abs y=k-1\ge1$ arises from exactly $r$ pairs $(x,\ell)=(y\ell,\ell)$, one for each of the $r$ letters $\ell$ that do not cancel the last letter of $y$.
This proves the first identity, and the second follows by dividing by $(rt)^k$, since $(rt)^{-k}f_{k+1}=rt\,Y_{k+1}$ and $r(rt)^{-k}f_{k-1}=t^{-1}Y_{k-1}$.

(b) A word $y$ of length $k+1$ has a parent $p$ of length $k$ (delete the first letter), and each $p$ with $\abs p=k\ge1$ has exactly $r$ children.
Given $\mathcal F_k$, the labels of the words of length $k+1$ are independent, and the label of a child of $p$ has law $T(\xi(p),\cdot)$.
Hence $\E[u(\xi(y))\mid\mathcal F_k]=t\,u(\xi(p))$, so $\E[f_{k+1}\mid\mathcal F_k]=rt\,f_k$ and $(Y_k)$ is a martingale.
Its mean is zero because $\sum_a\pi(a)u(a)=0$.
Moreover $\operatorname{Var}(u(\xi(y))\mid\mathcal F_k)=(Tu^2)(\xi(p))-t^2u(\xi(p))^2$, whose expectation is $1-t^2$ because $\xi(p)$ has law $\pi$ and $\pi$ is stationary.
There are $2dr^{k-1}$ words $p$ of length $k$, each with $r$ children, so $\E(f_{k+1}-rtf_k)^2=2dr^k(1-t^2)$.
Multiplying by $(rt)^{-2(k+1)}$ gives the formula.

(c) Orthogonality of martingale increments gives $\E Y_k^2\ge\E Y_1^2$.
For $Y_1=(rt)^{-1}\sum_{\abs x=1}u(\xi(x))$ the $2d$ summands have second moment $1$, and any two of them have covariance $\E[(Tu)(\xi(e))^2]=t^2$ (they are children of the root); so $\E Y_1^2=(rt)^{-2}(2d+2d(2d-1)t^2)=2d(1+rt^2)/(rt)^2$.

(d) Let $\abs x=\abs{x'}=k$.
If $x=x'$, then $\E u(\xi(x))u'(\xi(x'))=\sum_a\pi(a)u(a)u'(a)=0$.
Otherwise let $z$ be their last common ancestor, with $\abs z=m<k$.
Given $\xi(z)$, the labels $\xi(x)$ and $\xi(x')$ are independent, with conditional means $t^{k-m}u(\xi(z))$ and $t'^{k-m}u'(\xi(z))$, so $\E u(\xi(x))u'(\xi(x'))=(tt')^{k-m}\sum_a\pi(a)u(a)u'(a)=0$.

(e) By (a) and (b), $\norm{(A-\lambda)Y_K}^2\le2(rt)^2c(rt^2)^{-K}+2t^{-2}c(rt^2)^{-(K-1)}$, which tends to $0$ because $rt^2>1$, while $\norm{Y_K}$ stays bounded below by (c).
\end{proof}

\subsection{Existence of the outliers}\label{sec:existence}
\begin{lemma}\label{lem:RR}
For all $m\ge1$, $M>0$, and $\delta>0$ there is $\eps>0$ with the following property.
Let $S$ be a real symmetric matrix, let $\mu_1,\dots,\mu_m\in[-M,M]$, and let $x_1,\dots,x_m$ be vectors with $\abs{\langle x_i,x_j\rangle-\delta_{ij}}\le\eps$ and $\norm{(S-\mu_i)x_i}\le\eps$ for all $i,j$.
Then for every $s\in\R$, $S$ has at least $\#\{i:\mu_i>s+\delta\}$ eigenvalues larger than $s$.
\end{lemma}
\begin{proof}
Let $X$ be the matrix with columns $x_i$, $G=X^{\mathsf T}X$, $D=\operatorname{diag}(\mu_i)$, and $E=SX-XD$.
Then $\norm E\le\sqrt m\,\eps$ and $\norm{G-I}\le m\eps$.
Let $Y=XG^{-1/2}$, which has orthonormal columns, and let $C=Y^{\mathsf T}SY$.
Since $X^{\mathsf T}SX=GD+X^{\mathsf T}E$, we get $C=G^{1/2}DG^{-1/2}+G^{-1/2}X^{\mathsf T}EG^{-1/2}$.
For $\eps$ small depending on $m,M,\delta$ this gives $\norm{C-D}\le\delta$.
By Weyl's inequality, $C$ has at least $\#\{i:\mu_i>s+\delta\}$ eigenvalues larger than $s$, and by Cauchy interlacing the $i$th largest eigenvalue of $S$ is at least the $i$th largest eigenvalue of $C$.
\end{proof}

\begin{proposition}\label{prop:existence}
For $\eta>0$ with $2\sqrt r+\eta\notin\{\abs{\lambda_j}:j\le k_*\}$, $\Prob(\mathrm{Out}_N(\eta)\ge k_\eta)\to1$.
\end{proposition}
\begin{proof}
Let $s=2\sqrt r+\eta$, let $J=\{j:2\le j\le k_*\}$, and choose an orthonormal basis $(u_j)$ of $\ell^2(\pi)$ of eigenvectors of $T$, with $Tu_j=t_ju_j$ and $u_1=1$; then $u_j$ has mean zero for $j\ge2$.
Let $Y^{(j)}_k$ be the martingales of Lemma~\ref{lem:KS} for $u_j$, $j\in J$.
Let $J_+=\{j\in J:\lambda_j>s\}$ and $J_-=\{j\in J:\lambda_j<-s\}$; by the choice of $\eta$, there is $\delta>0$ such that $\abs{\lambda_j}>s+2\delta$ for $j\in J_+\cup J_-$.
Let $\eps>0$ be such that Lemma~\ref{lem:RR} holds with $M=2d$ and this $\delta$ for every $m\le\abs J$, and choose $K$ so large that $\norm{(A-\lambda_j)Y^{(j)}_K}_{L^2(\mu)}\le\eps\norm{Y^{(j)}_K}_{L^2(\mu)}/4$ for all $j\in J$ (Lemma~\ref{lem:KS}(e)).

For a cylinder function $f$, let $F_f\in\R^N$ be given by $F_f(v)=f(\xi_v)$, as in the proof of Proposition~\ref{prop:lowerkappa}, and for $j\in J$ put $F^{(j)}\coloneqq F_{Y^{(j)}_K}$.
Then $A_NF_f=F_{Af}$ for every cylinder function $f$, so $A_NF^{(j)}=F_{AY^{(j)}_K}$ and hence $(A_N-\lambda_j)F^{(j)}=F_{(A-\lambda_j)Y^{(j)}_K}$.
Let $a_j=\norm{Y^{(j)}_K}_{L^2(\mu)}>0$ and $m_j=\frac1N\sum_vF^{(j)}(v)$.
By Lemma~\ref{lem:empirical}, applied to the bounded cylinder functions $Y^{(i)}_KY^{(j)}_K$, $Y^{(j)}_K$, and $((A-\lambda_j)Y^{(j)}_K)^2$, in probability $N^{-1}\langle F^{(i)},F^{(j)}\rangle\to\langle Y^{(i)}_K,Y^{(j)}_K\rangle_{L^2(\mu)}=\delta_{ij}a_i^2$ (Lemma~\ref{lem:KS}(d)), $m_j\to0$, and $N^{-1}\norm{(A_N-\lambda_j)F^{(j)}}^2\to\norm{(A-\lambda_j)Y^{(j)}_K}^2\le(\eps a_j/4)^2$.
Let $P_\perp$ be the orthogonal projection onto $\one^\perp$ and $x_j=P_\perp F^{(j)}/\norm{P_\perp F^{(j)}}$.
Since $\norm{P_\perp F^{(j)}}^2=\norm{F^{(j)}}^2-Nm_j^2$ and $A_N$ commutes with $P_\perp$, with probability tending to one we have $\abs{\langle x_i,x_j\rangle-\delta_{ij}}\le\eps$ and $\norm{(A_N^\circ-\lambda_j)x_j}\le\norm{(A_N-\lambda_j)F^{(j)}}/\norm{P_\perp F^{(j)}}\le\eps$, where $A_N^\circ$ is the restriction of $A_N$ to $\one^\perp$.

On this event, Lemma~\ref{lem:RR} applied to $S=A_N^\circ$ and the vectors $x_j$, $j\in J_+$, shows that $A_N^\circ$ has at least $\abs{J_+}$ eigenvalues larger than $s$; applied to $S=-A_N^\circ$ and $j\in J_-$, it shows that $A_N^\circ$ has at least $\abs{J_-}$ eigenvalues smaller than $-s$.
So $\mathrm{Out}_N(\eta)\ge\ind{2d>s}+\abs{J_+}+\abs{J_-}=k_\eta$, the first term coming from the eigenvalue $2d=\lambda_1$ of $A_N$ with eigenvector $\one$.
\end{proof}

\subsection{Proof of Theorem~\ref{thm:outliers}}
The first assertion $\E\,\mathrm{Out}_N(\eta)\to k_\eta$ is Proposition~\ref{prop:expout}.
By Proposition~\ref{prop:existence}, $\Prob(\mathrm{Out}_N(\eta)\ge k_\eta)\to1$.
Put $Y\coloneqq(\mathrm{Out}_N(\eta)-k_\eta)^+$.
Then $\E Y=\E(\mathrm{Out}_N(\eta)-k_\eta)+\E(k_\eta-\mathrm{Out}_N(\eta))^+\le o(1)+k_\eta\Prob(\mathrm{Out}_N(\eta)<k_\eta)\to0$, so $\Prob(Y\ge1)\to0$.
Together with $\Prob(\mathrm{Out}_N(\eta)\ge k_\eta)\to1$ this gives $\Prob(\mathrm{Out}_N(\eta)=k_\eta)\to1$.
By Lemma~\ref{lem:extB}(b), $\abs{\lambda_j}>2\sqrt r$ for all $j\le k_*$, so $\eta_0>0$.
For $0<\eta<\eta_0$ the exceptional values are excluded and $k_\eta=k_*$, which is (b).
For (a), $\mathrm{Out}_N(\eta)$ is nonincreasing in $\eta$, so $\mathrm{Out}_N(\eta)\le\mathrm{Out}_N(\eta')$ for $\eta'=\min(\eta,\eta_0/2)$, and $\mathrm{Out}_N(\eta')=k_*$ with high probability.
\qed

\begin{remark}
One can also try to replace Proposition~\ref{prop:existence} by a variance estimate, applying the polynomial method to $\E[(\Tr h(A_N))^2]$ for $h$ supported outside the bulk.
This requires an extension of Theorem~\ref{thm:rational} to products of two fixed-point counts and an analysis of the resulting covariance coefficient, which is a bilinear analogue of Theorem~\ref{thm:adjsupport}.
The eigenfunctions of Lemma~\ref{lem:KS} avoid this.
\end{remark}

\subsection{Proof of Corollary~\ref{cor:specK}}
\emph{The inclusion $\supseteq$.}
Let $2\le j\le k_*$, let $u_j$, $t_j$ be as in the proof of Proposition~\ref{prop:existence}, and let $Y_k=Y^{(j)}_k$ be the martingale of Lemma~\ref{lem:KS}.
Its increments are orthogonal with variances $c(rt_j^2)^{-i}$, which are summable, and $\norm{Y_k}\ge\norm{Y_1}>0$.
So $Y_k\to Y_\infty^{(j)}$ in $L^2(\mu)$, with $\norm{Y_\infty^{(j)}}>0$, and $Y_\infty^{(j)}$ has mean zero, so it lies in $L^2_0(\mu)$.
The operator $A$ is bounded on $L^2(\mu)$ and $(A-\lambda_j)Y_k\to0$ by Lemma~\ref{lem:KS}(a),(b), so $(A-\lambda_j)Y^{(j)}_\infty=0$.
Thus $\lambda_j$ is an eigenvalue of $A(\kappa^0)$, and $\abs{\lambda_j}>2\sqrt r$ by Lemma~\ref{lem:extB}(b).
Since the $u_j$ are orthogonal, Lemma~\ref{lem:KS}(d) shows that the functions $Y^{(j)}_\infty$ are orthogonal; this gives the lower bound on the dimension of the eigenspace.

\emph{The inclusion $\subseteq$.}
Let $x\in\spec A(\kappa^0)$ with $\abs x>2\sqrt r$, and suppose $x\ne\lambda_j$ for $2\le j\le k_*$.
Choose $\eps>0$ such that $[x-2\eps,x+2\eps]$ is disjoint from $[-2\sqrt r,2\sqrt r]$ and from all $\lambda_j$, $2\le j\le k_*$, and let $h\colon\R\to[0,1]$ be smooth with $h=1$ on $W=(x-\eps,x+\eps)$ and $h=0$ outside $(x-2\eps,x+2\eps)$.

First, $\Prob(A_N^\circ\text{ has an eigenvalue in }W)\to1$.
Indeed, put $c=(2d+\abs x)^2+1$ and $Q=c-(\sum_\ell\ell-x)^2\in\R[F_d]$.
All eigenvalues $y$ of $A_N^\circ$ and of $A(\lambda\oplus\kappa^0)$ lie in $[-2d,2d]$, so $\norm{Q(U_N)}=c-\min_y(y-x)^2$, the minimum over the eigenvalues of $A_N^\circ$, and $\norm{Q(\lambda\oplus\kappa^0)}=c-\min(y-x)^2=c$ over the spectrum of $A(\lambda\oplus\kappa^0)$, which contains $x$.
By Theorem~\ref{thm:main}, $\min_y(y-x)^2\to0$ in probability over the eigenvalues of $A_N^\circ$, which is the claim.

Second, on this event $\Tr h(A_N^\circ)\ge1$, so $\E\Tr h(A_N^\circ)\ge\Prob(\Tr h(A_N^\circ)\ge1)\to1$.
On the other hand $h$ vanishes near $[-2\sqrt r,2\sqrt r]$, and the eigenvalue $2d$ of $A_N$ on the constant vector contributes $h(2d)=h(\lambda_1)$, so by \eqref{eq:expcount}, $\E\Tr h(A_N^\circ)=\E\Tr h(A_N)-h(2d)\to\sum_{j=2}^{k_*}h(\lambda_j)=0$.
This is a contradiction.
\qed

%==============================================================
\section{Remarks}\label{sec:remarks}
%==============================================================

\subsection{Relation to the literature}
For a single color, Theorem~\ref{thm:main} is the theorem of Bordenave and Collins \cite{BC} with the tail bound of \cite[Theorem~3.9]{CGTV}.
The color non-backtracking matrix $\NB$ is the analogue, for exactly prescribed edge counts, of the non-backtracking operators used for sparse stochastic block models \cite{BLM}, and the threshold $\abs\theta=r^{-1/2}$ in Example~\ref{ex:two} is the Kesten--Stigum threshold.

%==============================================================

\end{document}